\documentclass[11pt,reqno]{amsart}

\usepackage{nonlocal}

\title[Uniqueness and stability for fractional semilinear equations]{Uniqueness and stability for\\fractional semilinear equations}
\author{Henri Berestycki, Cole Graham, Juncheng Wei, Ke Wu}

\contact{HB}{%
  Department of Mathematics, University of Maryland, College Park, MD 20742, USA;
  CAMS, \'{E}cole des hautes \'{e}tudes en sciences sociales and CNRS, Paris, France;
  Institute for Advanced Study, HKUST, Hong Kong%
}{hberes@umd.edu} %
\contact{CG}{Department of Mathematics, University of Wisconsin--Madison, Madison, WI, USA}{graham@math.wisc.edu} %
\contact{JW}{Department of Mathematics, Chinese University of Hong Kong, Shatin, NT, Hong Kong}{wei@math.cuhk.edu.hk} %
\contact{KW}{School of Mathematics, Yunnan Normal University, Kunming, 650500, China}{kewu@ynnu.edu.cn}

\date{\today}

\begin{document}
\begin{abstract}
  We study qualitative properties of fractional semilinear equations with unbalanced nondegenerate nonlinearities.
  We prove that every bounded stable solution of $(-\Delta)^s u=f(u)$ in $\R^d$ is constant for every $s\in(0,1)$.
  We apply this to the Dirichlet problem in uniformly Lipschitz epigraphs.
  If the epigraph is bounded from below, we show that positive bounded solutions are monotone.
  If the nonlinearity is bistable, we thereby prove uniqueness, while in more general epigraphs we show there is a distinguished strictly stable solution.
  We also treat ``field-type'' nonlinearities.
  Our arguments draw on geometric integral quantities, the method of moving planes, and the stable-compact framework.
\end{abstract}

\maketitle

\section{Introduction}

We study bounded solutions of the fractional semilinear equation
\begin{equation}
  \label{1}
  (-\Delta)^{s} u= f(u)\quad\text{in}~\R^{d}
\end{equation}
for $s\in(0, 1)$ and $d\geq 1$.
Solutions $u$ represent equilibria of reaction-diffusion equations with L\'evy diffusion; see \cite{Gui-Zhao2015,Hardy-Wei2017,Cabre2013}, and the references therein.
We are interested in the interplay between stability, monotonicity, and uniqueness in \eqref{1} in both the whole space and in epigraphs with Dirichlet exterior conditions.

\subsection{Setup}

Given $s \in (0, 1),$ we consider the fractional Laplacian $(-\Delta)^{s}u$ defined by the Cauchy principal value
\begin{equation}
  \label{fractional}
  (-\Delta)^{s}u(x) \coloneqq \const_{d,s}\,\textrm{PV}\!\!\int_{\R^{d}}\frac{u(x)-u(z)}{|x-z|^{d+2s}} \d z,
\end{equation}
with $\const_{d,s} > 0$ chosen so that $(-\Delta)^s$ has Fourier symbol $\abs{\xi}^{2s}$.
This is the generator of an isotropic $2s$-stable L\'evy process, a stochastic process that moves through a flurry of short- and long-range jumps~\cite{Bertoin1996}.
In applications, equations of the form \eqref{1} model the equilibria of nonlinear systems involving such jump dispersal.

We always assume that the nonlinearity $f \colon \R \to \R$ is nondegenerate and unbalanced in the following sense:
\begin{enumerate}[label = \textup{(N)}]
\item $f\in \m{C}_\loc^{1,\gamma}$ for some $\gamma>(1-2s)_+$, every root of $f$ is nondegenerate, and if $\al$ and $\beta$ are distinct stable roots (meaning $f'(\al),f'(\beta)<0$), then $\int_\al^\beta f \neq 0.$
  \label{hyp:nonlin}
\end{enumerate}
One can view \eqref{1} as the Euler--Lagrange equation for critical points of a functional that involves the antiderivative of $f$; see \eqref{variation} below.
The integral condition $\int_\al^\beta f \neq 0$ in \ref{hyp:nonlin} ensures that the stable roots of $f$ have distinct heights in this energy landscape, so \eqref{1} always favors one stable root over another.
In particular, this rules out symmetric double-well potentials such as Allen--Cahn.

Many of our results in epigraphs require stronger conditions on the nonlinearity.
In this setting we focus on nonnegative solutions, so we impose these conditions on $[0,\infty)$.
We say $f$ is \emph{bistable} if in addition to \ref{hyp:nonlin},
\begin{enumerate}[label = \textup{(B)}]
\item
  $f|_{[0,\infty)}$ has exactly two stable roots, $0$ and $1$, and exactly one unstable root $\theta \in (0, 1)$.
  Moreover, $\int_0^1 f > 0$.
  \label{hyp:bistable}
\end{enumerate}
A model example is $f(u) = u(1-u)(u -\theta)$ for $\theta \in (0,1/2)$.
In biology and ecology, such nonlinearities model the ``Allee effect,'' in which low population densities are unfavorable and lead to depletion.
In this context, \eqref{1} describes the equilibrium of a population subject to L\'evy dispersal and the Allee effect.
The sign $\int_0^1 f > 0$ is necessary to obtain nontrivial solutions of the exterior Dirichlet problem \eqref{main} below; see~Lemma~\ref{lem:nonexistence}.

Instead, we say that $f$ is \emph{field} type if \ref{hyp:nonlin} holds and
\begin{enumerate}[label = \textup{(F)}]
\item $f|_{[0,\infty)}$ has exactly one stable root, $0$, and exactly one unstable root.
  \label{hyp:field}
\end{enumerate}
A model example is $f(u) = -u + |u|^{p-1} u$ with $p>1$.
Such nonlinearities arise in physics and describe, for example, solitons in nonlinear dispersive equations.
\begin{figure}[t]
  \centering
  \includegraphics[width=0.7\linewidth]{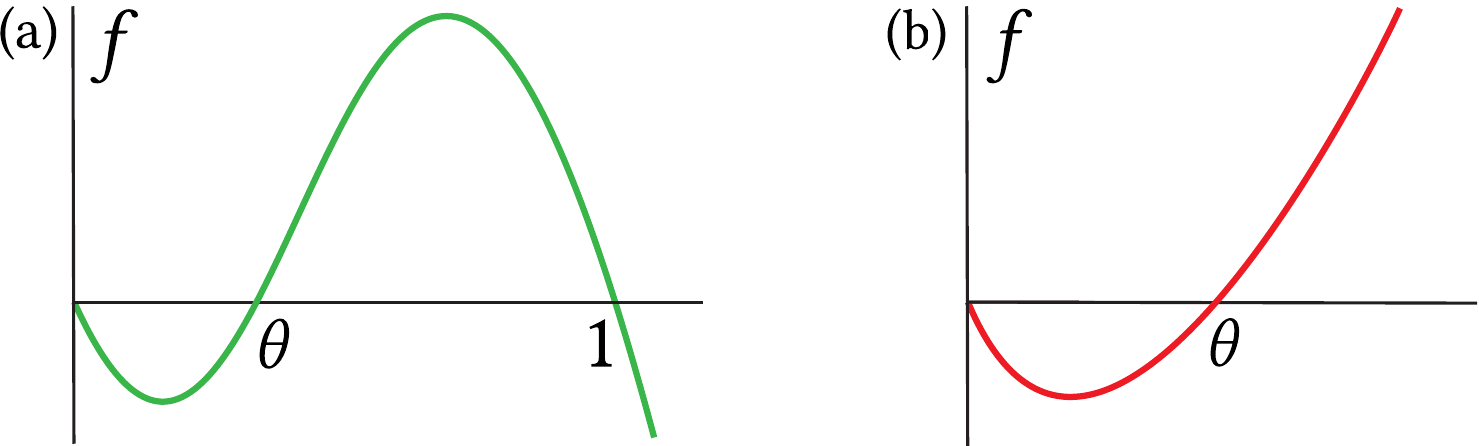}
  \caption[Bistable and field-type nonlinearities]{(a) Bistable and (b) field-type nonlinearities.}
  \label{fig:nonlin}
\end{figure}
\begin{definition}
  \label{weak solutions}
  A function $u\in L^{\infty}(\R^d)$ is a \emph{weak solution} of \eqref{1} if
  \begin{equation*}
    \int_{\R^{d}} [u (-\Delta)^s \varphi - f(u) \varphi] = 0
  \end{equation*}
  for every $\varphi\in \m{C}_\cc^\infty(\R^{d})$.
  In addition, we say $u$ is \emph{stable} if for all such $\varphi$,
  \begin{equation*}
    \int_{\R^{d}} [\varphi (-\Delta)^s \varphi - f'(u)\varphi^{2}] \geq 0.
  \end{equation*}
\end{definition}
Thanks to regularity theory for the fractional Laplacian~\cite{Silvestre2007,Cabre-Sire2014,Jin-Li-Xiong2014} and our assumption that $f \in \m{C}_\loc^{1,\gamma}$ for $\gamma > (1 - 2s)_+$, any $L^\infty$ weak solution is automatically $\m{C}^{2,\al}$ for some $\al > 0$.

\subsection{Main results}
The first part of this paper is concerned with a Liouville-type characterization of bounded stable solutions of~\eqref{1} in all of space.

\begin{theorem}
  \label{main theorem}
  Assume \ref{hyp:nonlin}.
  In any dimension, if $u$ is a bounded stable solution of \eqref{1}, then $u$ is constant.
\end{theorem}
In particular, every bounded stable solution is identically equal to one of the stable roots of $f$.
If $f$ has no stable roots, then \eqref{1} has no bounded stable solutions.

The ``unbalanced'' condition $\int_\al^\beta f \neq 0$ in \ref{hyp:nonlin} is necessary for Theorem~\ref{main theorem}: if there are consecutive stable roots $\al,\beta$ with $\int_\al^\beta f = 0$, then \eqref{1} admits a monotone one-dimensional solution connecting $\alpha$ to $\beta$~\cite{Cabre-Sire2015}, which is thus stable but not constant.
A classification of stable solutions for general nonlinearities is known in $d \leq 2$ thanks to work of Cabr\'e and Sire~\cite{Cabre-Sire2014,Cabre-Sire2015} in $\R$ and a 1D symmetry result of Sire and Valdinoci~\cite{Sire-Valdinoci} in $\R^2$.
Under the unbalanced condition~\ref{hyp:nonlin}, Theorem~\ref{main theorem} extends the classification to all dimensions.

For KPP nonlinearities, the first author, Roquejoffre, and Rossi~\cite{BerRoqRos11} established a Liouville theorem without requiring stability; see also~\cite{Cabre2013} for more general operators.
The broader class of nonlinearities considered here (including bistable and field-type) requires a different argument because the equation may admit nontrivial unstable solutions; e.g., see~\cite{FraLen13,FraLenSil16}.
The proof of Theorem~\ref{main theorem} makes use of a geometric integral quantity introduced by Sire and Valdinoci~\cite{Sire-Valdinoci} and inspired by a local identity of Sternberg and Zumbrun~\cite{SteZum98a,SteZum98b}.
Drawing on work of Liu, Wang, and the last two authors~\cite{LiuWanWeiWu24} on the local equation
$-\Delta u = f(u)$, we use geometric arguments to constrain the volume of space where $u$ is not near a stable root of $f$.
For the fractional problem, this approach is much more involved due to the long-range interactions in \eqref{1}, which prevent exponential decay in the stable region and call for new gradient estimates.
In addition, our proof uses the Caffarelli--Silvestre~\cite{Caffarelli-Silvestre2007} extension of \eqref{1} to $\R_+^{d+1}$, which requires care in estimating the dimensional growth of various integrals; for details, see Section~\ref{sec:classification}.
\medskip

The second part of the paper concerns a fractional Dirichlet problem in unbounded epigraphs of the form
\begin{equation*}
  \Omega = \bigl\{(x',y)\in\R^{d-1}\times\R:y>\phi(x')\bigr\},
\end{equation*}
for a uniformly Lipschitz function $\phi \colon \R^{d-1} \to \R$.
When $d = 1$, $\phi$ is a constant and $\Omega$ is a half-line.
We consider solutions of the exterior Dirichlet problem
\begin{equation}
  \label{main}
  \begin{cases}
    (-\Delta)^s u = f(u) & \text{in } \Omega,\\
    u = 0 & \text{in } \Omega^\cc.
  \end{cases}
\end{equation}
We use the same weak Definition~\ref{weak solutions}, but we restrict the test functions to $\varphi \in \m{C}_\cc^\infty(\Omega)$ and additionally assume that $u$ is continuous up to the boundary.
Then fractional regularity theory ensures that $u$ is $\m{C}^{2,\al}$ in the interior and H\"older continuous up to the boundary; see Lemma~\ref{boundary-reg} below.
For a bistable nonlinearity, the maximum principle implies that bounded solutions take values in $[0,1]$.
Every nontrivial nonnegative solution is strictly positive in $\Omega$, and the existence of such solutions follows from the unbalanced hypothesis $\int_0^1 f > 0$; see Proposition~\ref{existence} below.

Our second main result establishes vertical monotonicity and uniqueness provided $\Omega$ is \emph{bounded from below}.
\begin{theorem}
  \label{main theorem2}
  Assume $f$ satisfies \ref{hyp:nonlin} and $0$ is a stable root of $f$.
  Let $\Omega\subset\R^{d}$ be a uniformly Lipschitz epigraph that is bounded from below, meaning $\inf \phi > -\infty$.
  If $u$ is a positive bounded solution of \eqref{main}, then
  \begin{equation*}
    \partial_yu>0 \quad\text{in } \Omega.
  \end{equation*}
  Moreover, if $f$ is bistable in the sense of \ref{hyp:bistable}, there is exactly one positive bounded solution.
  If $f$ is field-type~\ref{hyp:field}, there is no positive bounded solution.
\end{theorem}

In the local setting, the first three authors obtained a similar result in~\cite{BerGraWei26}.
That work draws an important distinction between epigraphs that are bounded from below and those that are not, establishing uniqueness in the former and multiplicity in the latter under some additional conditions.
This reflects the complexity of bistable (or more general) equations, in which solutions might, in principle, converge to various unstable whole-space solutions far from $\partial\Omega$.
The semi-boundedness of $\Omega$ used in~\cite{BerGraWei26} and Theorem~\ref{main theorem2} ultimately rules out such unstable limits.
If the nonlinearity is instead ``monostable'' with 0 unstable and 1 stable, then the only possible far-field limit is $1$, which permits a classification in arbitrary Lipschitz epigraphs regardless of semi-boundedness.
This is a result of the first author with Caffarelli and Nirenberg~\cite{BerCafNir97b} in the local setting, and of Dipierro, Soave, and Valdinoci~\cite{DipSoaVal17} for the fractional equation \eqref{main}.

For general nonlinearities, Barrios, Del Pezzo, Garc\'ia-Meli\'an, and Quaas~\cite{BarDelGarQua17} established monotonicity in the half-space.
Under~\ref{hyp:nonlin}, Theorem~\ref{main theorem2} extends this monotonicity to every epigraph that is bounded from below and furthermore establishes uniqueness in the bistable setting.
The proof is based on the method of moving planes for nonlocal equations pioneered in \cite{CheLiLi17,JarWet16}.
An important difficulty is the fact that the domain need not be coercive, meaning its sublevel sets may be unbounded.
We use the stable-compact method developed by the first two authors~\cite{BerGra26} to overcome this loss of compactness.
This is a rather delicate task because the method uses distinct approaches in two complementary subdomains, and it is not clear that the nonlocal interaction in \eqref{main} permits such a decomposition.
We overcome this difficulty using a new maximum principle for unbounded domains based on the principal eigenvalue (Proposition~\ref{MP}).
\medskip

For bistable nonlinearities, Theorem~\ref{main theorem2} establishes the uniqueness of a positive bounded solution in epigraphs that are bounded from below.
It is not presently clear whether uniqueness fails when $\Omega$ is unbounded from below, though analogy with the local problem suggests this may be so~\cite{BerGraWei26}.
Nonetheless, under a stronger regularity condition, we show that there is a distinguished \emph{strictly stable} solution.
That is, a solution whose linearization has positive principal eigenvalue; for a precise statement, see Section~\ref{sec:PE} below.
In a minor abuse of notation, we say ``$\phi$ is uniformly $\m{C}^{1,1}$'' when $\nab \phi$ and $\Der^2 \phi$ are uniformly bounded.
We do not require $\phi$ itself to be uniformly bounded.
\begin{theorem}
  \label{stable-intro}
  If $f$ satisfies \ref{hyp:bistable} and $\phi$ is uniformly $\m{C}^{1,1}$, then \eqref{main} admits exactly one positive bounded solution $u$ that is strictly stable.
  This solution is also the unique solution that converges to $1$ uniformly as $\dist(\anon, \Omega^\cc) \to \infty$.
  If $f$ satisfies \ref{hyp:field}, then there is no positive bounded strictly stable solution.
\end{theorem}
We emphasize that this does not assume that $\Omega$ is bounded from below.
The first three authors showed a local form of this result in~\cite{BerGraWei26}.

The core of Theorem~\ref{stable-intro} is the fact that a solution converging to $1$ in the interior is strictly stable.
Informally, because $u$ is near a stable state deep in the interior, the eigenvalue problem is effectively localized to a strip near $\partial\Omega$.
This confinement should produce a spectral gap, but there is a major complication: a strip along the boundary is not compact.
We use a delicate sequence of estimates based on the boundary Harnack principle to circumvent this lateral noncompactness.
Again, the long-range interactions in \eqref{main} are potentially a major obstacle, as they threaten the local Harnack computations at the heart of the proof.
A key tool in our favor is a fractional form of Green's second identity that remarkably involves a \emph{local} integral of boundary behavior.
This has been observed before~\cite{Abatangelo15,Grubb20} and is closely related to the fractional Pohozaev identity~\cite{RosOtoSer14b}.
Here we require Green's identity in a novel configuration and therefore prove a suitable one-sided variant.

\subsection{Related work}

The literature on semilinear elliptic equations is vast, so we discuss only a small selection of works that are most closely related to our investigation, in addition to the references already cited.

\subsubsection*{Local equations}

The classification of stable solutions is a major theme in the theory of local semilinear elliptic equations.
In the whole space, De Giorgi's conjecture~\cite{deGiorgi} on the Allen--Cahn equation has been particularly fruitful, leading to a profusion of deep work~\cite{dPKW,AC,GG,Savin,LiuLuoWanWeiWeiWu26,ChaFerFigFloSer26} including a claimed solution of the full conjecture by an internal OpenAI model~\cite{OAI26}.
The geometric complexity of the Allen--Cahn equation stems from its balanced structure, featuring two stable states at the same energy level.
Under the unbalanced hypothesis in \ref{hyp:nonlin}, the last two authors with Liu and Wang~\cite{LiuWanWeiWu24} have shown that all bounded stable solutions are constant, the local predecessor of our Theorem~\ref{main theorem}.
This resolves a conjecture of Dancer~\cite{Dancer10} for local equations in the unbalanced setting.

Boundary conditions can greatly alter the solution space, and epigraphs have long served as an important subclass that illustrates this effect.
In contrast to the whole space, Esteban and Lions showed that coercive epigraphs do not support localized ``ground state'' solutions for quite general nonlinearities~\cite{EL}.
Half-spaces, and more generally epigraphs that are bounded from below, retain some of this rigidity~\cite{BG22,DupFar,BerGraWei26}.
If the nonlinearity is monostable, this structural condition is irrelevant: one has rigidity in all epigraphs that are uniformly Lipschitz~\cite{BerCafNir97b} and beyond~\cite{BerGra25}.
In the half-space, the Lane--Emden equation $f(u) = u^p$ has inspired a great deal of work aimed at showing that the only nonnegative solution is zero~\cite{GidSpr81,Dancer92,Farina,CheLinZou14,DupSirSou22,DupFarPet23}.
Despite its similarity at large values, Lane--Emden differs significantly from the field-type equations considered here due to its neutral linearization at zero.

\subsubsection*{Nonlocal problems}

De Giorgi's conjecture has likewise driven much work on the fractional Allen--Cahn equation.
Here the parameter $s$ plays an important role: at large scales, Allen--Cahn interfaces resemble classical minimal surfaces when $s \geq 1/2$, but involve a fractional perimeter when $s < 1/2$~\cite{SavVal12}.
For this reason, progress on De Giorgi's conjecture has advanced separately in the cases $s < 1/2$~\cite{DipFarVal18,DipSerVal20}, $s = 1/2$~\cite{CabSol05,CabCin10,FigSer20,Savin19}, $s > 1/2$~\cite{CabCin14,Savin18}, and all $s \in (0, 1)$~\cite{Sire-Valdinoci}.
As a brief snapshot of the state of the art, unconditional rigidity of monotone solutions is presently known in $\R^3$ when $s \neq 1/2$~\cite{DipFarVal18,CabCin14} and $\R^4$ when $s = 1/2$~\cite{FigSer20}.
Remarkably, Figalli and Serra~\cite{FigSer20} obtained rigidity in $\R^4$ for $(-\Delta)^{1/2}$ \emph{before} the same was known for $-\Delta$~\cite{LiuLuoWanWeiWeiWu26,ChaFerFigFloSer26}.
It is expected that the optimal threshold for rigidity is $d \leq 7$ when $s$ is sufficiently small~\cite{DavdelPinWei18,GuiQiaWeiZha26,Palatucci26}, rather than $d \leq 8$ for larger $s$ and the local problem.
Classifications of stable solutions in other nonlocal equations in the whole space include~\cite{DupSir10,DavDupWei17,Sire-Valdinoci,HamRosOtoSirVal17}.

Fractional problems in nontrivial domains have also attracted extensive attention.
In general Lipschitz epigraphs, Dipierro, Soave, and Valdinoci showed monotonicity and uniqueness for monostable nonlinearities~\cite{DipSoaVal17}, in analogy with~\cite{BerCafNir97b}.
Much more is known in the half-space.
Fall and Weth~\cite{FalWet16} and Quaas and Xia~\cite{QuaXia15} established the monotonicity of bounded solutions for positive, increasing nonlinearities.
Barrios, Del Pezzo, Garc\'ia-Meli\'an, and Quaas generalized this to \emph{any} $\m{C}_\loc^1$ nonlinearity~\cite{BarDelGarQua17}.
This striking result is stronger than what is possible in the local setting, as the nonlocal interaction rules out certain periodic solutions that arise in the local problem~\cite{BerCafNir97a}.
Subsequent efforts have relaxed the boundedness hypothesis in different directions~\cite{Li24,CheGuoWu26}.

As in the local setting, many works have focused on the Lane--Emden equation with $f(u) = u^p$, steadily generalizing the nonexistence of positive solutions in the half-space.
Fall and Weth~\cite{FalWet12,FalWet16} and Quaas and Xia~\cite{QuaXia15} ruled out ground states and bounded solutions.
In a landmark paper, Chen, Fang, and Yang~\cite{CheFanYan15} then eliminated all positive solutions for subcritical and critical equations without any growth condition, which has since been generalized to other operators~\cite{BirDuGal25}.
Other works including~\cite{FalWet12,WanWei21} have considered more general classes of unbounded domains, such as certain star shapes.

\subsection*{Organization}

In Section~\ref{sec:prelim}, we recall well-known properties of the fractional Laplacian.
We classify stable solutions in the whole space in Section~\ref{sec:classification}, proving Theorem~\ref{main theorem}.
Section~\ref{sec:eigenvalue} collects a number of results regarding the principal eigenvalue.
We use these in Section~\ref{sec:epigraphs} to study epigraphs and prove Theorem~\ref{main theorem2}.
Section~\ref{sec:stability} treats stability in epigraphs (Theorem~\ref{stable-intro}).

\section{Fractional preliminaries}
\label{sec:prelim}

In this section, we collect standard notation, formul\ae, and results involving the fractional Laplacian and the principal eigenvalue.

\subsection{Norms and function spaces}
\label{sec:spaces}

A calculation shows that for all $g,h \in \m{C}_\cc^\infty(\R^d)$,
\begin{equation}
  \label{inner}
  \braket{g,(-\Delta)^s h}_{L^2} = \frac{\const_{d,s}}{2} \int_{\R^d \times \R^d} \frac{[g(x) - g(z)][h(x) - h(z)]}{\abs{x - z}^{2s+d}} \d x \ds z \eqqcolon \braket{g,h}_{\dot H^s}.
\end{equation}
We define the corresponding homogeneous Sobolev norm $\norm{g}_{\dot H^s}^2 = \braket{g,g}_{\dot H^s}$.
Let $H_\loc^s(\R^d)$ denote the set of functions $g$ such that $\norm{\psi g}_{\dot H^s} < \infty$ for every $\psi \in \m{C}_\cc^\infty(\R^d)$.
Given an open set $U \subset \R^d$,
let $H_0^s(U)$ denote the closure of $\m{C}_\cc^\infty(U)$ with respect to the inhomogeneous Sobolev norm
\begin{equation*}
  \norm{g}_{H^s}^2 \coloneqq \norm{g}_{\dot{H}^s}^2 + \norm{g}_{L^2}^2.
\end{equation*}

Throughout the paper, we use the convention that $\m{C}$ is a Banach space of continuous functions with the uniform norm.
In particular, functions in $\m{C}$ are automatically uniformly bounded.
The same convention holds for higher-regularity H\"older spaces: $\m{C}^\al$ includes a uniform $\al$-H\"older seminorm.

Also, given an open set $U$, let $\delta_U$ denote the distance to $U^\cc$:
\begin{equation*}
  \delta_U(x) \coloneqq \dist(x,U^\cc).
\end{equation*}
We draw on fractional regularity results to upgrade the regularity of our weak solutions up to the boundary.
\begin{lemma}
  \label{boundary-reg}
  Let $u \in \m{C}(\R^d)$ be a weak solution of \eqref{main} in an open set $\Omega$.
  Then $u \in H_\loc^s(\R^d)$ and $u$ satisfies the energy formulation of \eqref{main}, namely
  \begin{equation}
    \label{energy-formulation}
    \braket{u, \varphi}_{\dot H^s} - \int_{\R^d} f(u) \varphi = 0 \ForAll \varphi \in \m{C}_\cc^\infty(\Omega).
  \end{equation}
  Moreover, $u$ is uniformly $\m{C}^{2,\al}$ in $\{\delta_\Omega \geq \eps\}$ for every $\eps > 0$ and some $\al > (2s-1)_+$.
  If $\Omega$ is uniformly Lipschitz, then $u \in \m{C}^\delta(\R^d)$ for some $\delta \in (0, 1)$ depending on $d,s,$ and~$\Omega$.
\end{lemma}
\begin{proof}
  The main point is to show that $u \in H_\loc^s(\R^d)$.
  Then \eqref{energy-formulation} holds, interior regularity follows from $\gamma > (1 - 2s)_+$ and~\cite{Cabre-Sire2014,Jin-Li-Xiong2014}, and boundary regularity from~\cite[Proposition~2.6.9]{FerReaRosOto24}.

  Let $\psi \in \m{C}_\cc^\infty(\R^d)$ and $\eps > 0$, and define $w \coloneqq (u - \eps)_+$.
  Because $u$ is continuous and vanishes in $\Omega^\cc$, $K \coloneqq \supp \psi \cap \{u \geq \eps\}$ is a compact subset of $\Omega$.
  Interior regularity~\cite{Silvestre2007} implies that $u$ is $H^s$ on a neighborhood of $K$ and the map $t \mapsto (t-\eps)_+$ is Lipschitz, so \eqref{inner} implies that $w$ is $H^s$ there as well.
  It follows that $\psi^2 w \in H_\cc^s(\Omega)$.
  By a routine approximation argument, $\psi^2 w$ is thus a valid test function in the weak form of \eqref{main}.
  We find:
  \begin{equation}
    \label{cutoff-test}
    \braket{u, \psi^2 w}_{\dot H^s} = \int_{\R^d} f(u) \psi^2 w \leq \norm{f(u)}_{L^\infty} \norm{u}_{L^\infty} \norm{\psi}_{L^2}^2.
  \end{equation}
  We now examine the left side through \eqref{inner}.
  We claim that
  \begin{equation}
    \label{alg-ineq}
    \begin{aligned}
      [(\psi^2 w)(x) - (\psi^2 w)(z)][u(x) - u(z)] \geq [(\psi w)&(x) - (\psi w)(z)]^2 \\
                                                                 &- w(x)w(z) [\psi(x) - \psi(z)]^2.
    \end{aligned}
  \end{equation}
  Indeed, if $u(x),u(z) \geq \eps$ then $u(x) - u(z) = w(x) - w(z)$ and this is an algebraic identity (with equality).
  If $u(x),u(z) < \eps$, both sides vanish.
  Finally, if $u(x) \geq \eps > u(z)$, then $w(z) = 0$ and $u(x) - u(z) \geq u(x) - \eps = w(x)$, so the left side is at least $(\psi w)^2(x)$, which is the right side.
  The case $u(z) \geq \eps > u(x)$ follows by symmetry.
  Having verified \eqref{alg-ineq}, we can use it in \eqref{inner} and rearrange to conclude from \eqref{cutoff-test} that
  \begin{equation*}
    \norm{\psi w}_{\dot{H}^s}^2 \leq \braket{u, \psi^2 w}_{\dot H^s} + \norm{u}_{L^\infty}^2 \norm{\psi}_{\dot{H}^s}^2 \leq \norm{f(u)}_{L^\infty} \norm{u}_{L^\infty} \norm{\psi}_{L^2}^2 + \norm{u}_{L^\infty}^2 \norm{\psi}_{\dot{H}^s}^2.
  \end{equation*}
  The right side is independent of $\eps$, so we can send $\eps \to 0$ and use Fatou to conclude that $\psi u_+ \in H^s$.
  A symmetric argument involving $-u$ yields $\psi u_- \in H^s$, so $\psi u \in H^s$.
  Since $\psi \in \m{C}_\cc^\infty(\R^d)$ was arbitrary, $u \in H_\loc^s(\R^d)$.
  As noted above, this completes the proof.
\end{proof}
This uniform continuity will allow us to extract locally uniform subsequential limits along various sequences in which the domain may vary.
Our weak definition of solution automatically implies that the limit is a solution in a limiting domain:
\begin{lemma}
  \label{limits}
  Let $(\Omega_n)_n$ be open subsets of $\R^d$ and let
  \begin{equation*}
    \Omega_\infty \coloneqq \bigl\{x \in \R^d : B_r(x) \subset \Omega_n \text{ for some } r > 0 \text{ and all sufficiently large } n\bigr\}.
  \end{equation*}
  Let $(v_n,F_n)_n$ be a sequence of continuous functions satisfying $(-\Delta)^s v_n = F_n$ weakly in $(\Omega_n)_n$, $v_n|_{\Omega_n^\cc} \equiv 0$, and
  \begin{equation}
    \label{UI}
    \lim_{M \to \infty} \limsup_{n \to \infty} \int_{\abs{x} \geq M} \frac{\abs{v_n(x)}}{\abs{x}^{2s + d}} \d x = 0.
  \end{equation}
  Suppose $(v_n,F_n)_n$ has a locally uniform limit $(v,F)$ as $n \to \infty$.
  Then $(-\Delta)^s v = F$ weakly in $\Omega_\infty$ and $v|_{\Omega_\infty^\cc} \equiv 0$.
  In particular, if $(u_n)_n$ is a uniformly bounded sequence of solutions of \eqref{main} in $(\Omega_n)_n$ and $u_n \to u$ locally uniformly, then $u$ solves \eqref{main} in~$\Omega_\infty$.
\end{lemma}
\begin{proof}
  The limit $v$ is continuous.
  Fix $\varphi \in \m{C}_\cc^\infty(\Omega_\infty)$.
  Its support is covered by finitely many balls from the definition of $\Omega_\infty$, so $\supp \varphi \subset \Omega_n$ for all large $n$.
  For such $n$,
  \begin{equation*}
    \int_{\R^d} v_n (-\Delta)^s \varphi = \int_{\R^d} F_n \varphi.
  \end{equation*}
  Using \eqref{fractional}, we can check that $\abs{(-\Delta)^s \varphi(x)} \lesssim \abs{x}^{-(d+2s)}$.
  Thus \eqref{UI} ensures that the left side above is uniformly integrable.
  Local boundedness implies the same on the right, so we can pass the limit through both to conclude that $(-\Delta)^s v = F$ weakly in $\Omega_\infty$.

  Now take $x \notin \Omega_\infty$.
  For every $k$, the ball $B_{1/k}(x)$ fails to lie in $\Omega_n$ for infinitely many $n$.
  We can therefore choose $n_k \to \infty$ and $x_k \in B_{1/k}(x) \setminus \Omega_{n_k}$, so $v_{n_k}(x_k) = 0$.
  Then locally uniform convergence and the continuity of $v$ give $v(x) = \lim_k v_{n_k}(x_k) = 0$.
  That is, $v \equiv 0$ in $\Omega_\infty^\cc$.

  The second statement involving $(u_n)_n$ follows from the first with $v_n = u_n$ and $F_n = f(u_n)$ because uniform boundedness implies \eqref{UI}.
\end{proof}

\subsection{Principal eigenvalue}
\label{sec:PE}

We next define the principal eigenvalue of a fractional Schr\"odinger operator.
Given a bounded potential $V \colon U \to \R$, consider $\m{L} = (-\Delta)^s + V$ acting on $H_0^s(U)$.
We define its principal eigenvalue through a variational formula:
\begin{equation}
  \label{Rayleigh}
  \lambda(\m{L},U) \coloneqq \inf_{\varphi \in H_0^s(U) \setminus \{0\}} \frac{\braket{\m{L} \varphi, \varphi}_{L^2(U)}}{\norm{\varphi}_{L^2}^2}
  = \inf_{\varphi \in H_0^s(U) \setminus \{0\}} \!\!\frac{\norm{\varphi}_{\dot{H}^s}^2 + \int_U V \varphi^2}{\norm{\varphi}_{L^2}^2}.
\end{equation}
We say a solution of \eqref{main} is \emph{stable} if $\lambda\bigl((-\Delta)^s - f'(u), \Omega\bigr) \geq 0$, and \emph{strictly stable} if the inequality is strict.
We note that density implies that one can take the infimum in \eqref{Rayleigh} over $\m{C}_\cc^\infty(U)\setminus \{0\}$, so this notion of stability agrees with Definition~\ref{weak solutions}.

\subsection{Extension}

In some steps, we realize the nonlocal problem \eqref{1} as a local problem in $\R_+^{d+1} = \R^d \times \R_+$ with a nonlinear Neumann boundary condition.
Let $P_{d,s}:\R_+^{d+1}\to[0, \infty)$ be the Poisson kernel given by
\begin{equation}
  \label{Poisson}
  P_{d, s}(x,y) \coloneqq \sigma_{d, s}\frac{y^{2s}}{(|x|^{2}+y^{2})^{\frac{d+2s}{2}}},
\end{equation}
with a normalization constant $\sigma_{d, s} > 0$ chosen so that
\begin{equation}
  \label{mass-1}
  \int_{\R^{d}}P_{d, s}(x, y) \d x=1 \ForAll y > 0.
\end{equation}
Given $u\in L^{\infty}(\R^{d})$, we let $U$ denote its extension to $\R_+^{d+1}$ via the convolution
\begin{equation}
  \label{fractional extension}
  U(x, y) \coloneqq [P_{d, s}(\anon,y)*u](x) \coloneqq \sigma_{d, s}\int_{\R^{d}}\frac{y^{2s}}{(|x-\xi|^{2}+y^{2})^{\frac{d+2s}{2}}}u(\xi) \d \xi.
\end{equation}
Caffarelli and Silvestre \cite{Caffarelli-Silvestre2007} proved that $U$ satisfies the equation
\begin{equation}
  \label{extension equation}
  \left\{\begin{array}{lll}
    {\rm div}(y^{1-2s}\nabla U)=0,\qquad~~ &\text{in }\R_+^{d+1},\\
    U(x, 0)=u,\qquad~~ &\text{on }\partial\R_+^{d+1},\\
    -d_{s}\lim_{y\rightarrow 0}y^{1-2s}\partial_{y}U(x, y)=(-\Delta)^{s}u,\qquad~~ &\text{on }\partial\R_+^{d+1},
  \end{array}
\right.
\end{equation}
for a certain constant $d_{s} > 0$.
This allows us to transform \eqref{1} into the local problem \eqref{extension equation}.

We write $\mathbf{x}=(x, y)\in\R_+^{d+1}$ and use $\m{B}$ to denote $(d+1)$-dimensional balls, in contrast to balls $B$ in $\R^d$.
Given $R > 0$ and $\mathbf{x} \in \R_+^{d+1}$, $\mathcal{B}_{R}(\mathbf{x})$ denotes the ball in $\R^{d+1}$ with radius $R$ and center $\mathbf{x}$.
For brevity, we write $\m{B}_R \coloneqq \m{B}_R(\mathbf{0})$.
If $x \in \R^d$, we let $\mathcal{B}_{R}^{+}(x)$ denote the upper half ball $\mathcal{B}_{R}(x,0)\cap\R_+^{d+1}$ centered at $(x,0) \in \partial \R_+^{d+1}$.
\begin{definition}
  \label{definition 2}
  A solution $U$ of \eqref{extension equation} is \emph{stable} if for all $\varphi \in \m{C}_\cc^\infty(\R^{d+1})$,
  \begin{equation}
    \label{stability condition}
    d_{s}\int_{\R_+^{d+1}}y^{1-2s}|\nabla\varphi|^{2} \d \mathbf{x}-\int_{\R^d} f'(u) \varphi^{2}(x,0) \d x\geq 0.
  \end{equation}
\end{definition}
This is tied to Definition~\ref{weak solutions} in the following sense:
\begin{lemma}
  If $u$ is a bounded stable solution of \eqref{1}, then $U$ defined by \eqref{fractional extension} is a stable solution of \eqref{extension equation}.
\end{lemma}
\begin{proof}
  This follows from the fact that the constant $d_{s}$ in \eqref{extension equation} is the optimal constant in the following trace inequality \cite[Section 5]{FraLen13}:
  \begin{equation*}
    \norm{\varphi(\anon, 0)}_{\dot{H}^s}^2 \leq d_{s}\int_{\R_+^{d+1}}y^{1-2s}|\nabla\varphi(\mathbf{x})|^{2} \d \mathbf{x} \ForAll \varphi \in \m{C}_\cc^\infty(\R^{d+1}).
  \end{equation*}
  Indeed, given $\varphi \in \m{C}_\cc^\infty(\R^{d+1})$, its trace $\varphi(\anon, 0)$ lies in $\m{C}_\cc^\infty(\R^d)$, so the stability of $u$ and the trace inequality yield \eqref{stability condition}.
\end{proof}

\section{Classification of stable solutions}
\label{sec:classification}

In this section, we classify stable solutions of \eqref{1}.

\subsection{Classification in one dimension}

We begin in 1D:
\begin{proposition}
  \label{pro1}
  Assume $f$ satisfies \ref{hyp:nonlin}.
  If $u$ is a bounded stable solution of \eqref{1} in $\R$, then $u$ is constant.
\end{proposition}
The proof is eased by the following notation:
\begin{definition}
  A root $a$ of $f$ is \emph{stable} if $f'(a)\leq0$.
  Let $\zst$ be the set of stable roots.
\end{definition}
In our setting, we assume all roots of $f$ are nondegenerate, so $a \in \zst$ implies \emph{strict} stability: $f'(a) < 0.$
Nondegenerate roots are isolated, so the range of a bounded solution $u$ of \eqref{1} encompasses only finitely many roots.
Thus without loss of generality, we may assume $\zst$ is finite when convenient.
For nonlinearities of the particular form \ref{hyp:bistable} or \ref{hyp:field}, $\zst=\{0,1\}$ or $\{0\}$ respectively.
\begin{proof}[Proof of Proposition~\ref{pro1}]
  By \cite[Lemma 6.2]{Cabre-Sire2015}, stable solutions are monotone.
  Since $u$ is bounded, the limits $\alpha_\pm = \lim_{x\to\pm\infty}u(x)$ are thus well defined.
  Stability is closed under limits (see Lemma~\ref{limit} below), so $\al_\pm \in \zst$.
  By (2.8) in Theorem~2.2(i) in~\cite{Cabre-Sire2014}, $\int_{\al_-}^{\al_+} f = 0$.
  Thus \ref{hyp:nonlin} implies that $\al_- = \al_+$, and by monotonicity the solution is constant.
\end{proof}

\subsection{Geometric control}
We now turn to higher dimensions.
We begin by recalling a geometric formula of Sire and Valdinoci~\cite{Sire-Valdinoci}.
Throughout, $U$ denotes the extension of a bounded solution $u$ of \eqref{1}.
Given $(x,y) \in \R_+^{d+1}$ with $\nabla_x U(x,y) \neq 0$, consider the level set
\begin{equation*}
  L \coloneqq \{z \in \R^d : U(z,y) = U(x,y)\}
\end{equation*}
of the horizontal slice $U(\cdot, y)$, which is a $\m{C}^2$ hypersurface near $x$.
Let $\nabla_L$ denote the tangential gradient along $L$, and let $\mathcal{K}(x,y)$ denote its total curvature at $x$, defined by $\mathcal{K}^2 \coloneqq \sum_{i=1}^{d-1} \kappa_i^2$ for principal curvatures $\kappa_1, \ldots, \kappa_{d-1}$.
We define the geometric quantity
\begin{equation*}
  \Theta[U] \coloneqq \mathcal{K}^2 \abs{\nabla_x U}^2 + \abs{\nabla_L \abs{\nabla_x U}}^2.
\end{equation*}
Where $\nabla_x U = 0$, we interpret $\Theta[U]$ as $0$.
Informally, $\Theta$ measures the extent to which $U(\anon, y)$ is not locally one-dimensional.
It was originally introduced for the (local) Allen--Cahn equation by Sternberg and Zumbrun~\cite{SteZum98a,SteZum98b}.
In our nonlocal setting, Sire and Valdinoci proved the following Poincar\'{e}-type inequality:
\begin{theorem}[\cite{Sire-Valdinoci}]
  \label{Sire-Valdinoci09}
  Suppose $U \in \m{C}_\loc^{2}(\R_+^{d+1})$ is a stable solution of \eqref{extension equation} such that $\nab_x U \in L^\infty(\mathcal{B}_R^+)$ for every $R > 0$.
  Then for all $R>0$ and $\varphi \in \Lip(\R^{d+1};\R)$ that vanishes in $\R_+^{d+1} \setminus \mathcal{B}_R$, we have
  \begin{equation*}
    \int_{\R_+^{d+1}}y^{1-2s}\varphi^{2} \Theta[U] \leq \int_{\R_+^{d+1}}y^{1-2s}|\nabla_{x}U|^{2}|\nabla\varphi|^{2}.
  \end{equation*}
\end{theorem}
\begin{remark}
  In \cite{Cabre2022}, Cabr\'{e} and Sanz-Perela derived a new geometric formula from the stability condition for $s=1/2$.
  However, their proof requires convexity of the nonlinearity.
  It is still unknown whether their arguments extend to $s\neq 1/2$.
\end{remark}
This result follows from making a particular choice of test function in the stability condition \eqref{stability condition}.
By density, Definition~\ref{definition 2} is equivalent to the stability notion in \cite{Sire-Valdinoci}, which uses Lipschitz test functions.
As a direct application, we obtain:
\begin{lemma}
  \label{lem3.1}
  In the setting of Theorem~\ref{Sire-Valdinoci09},
  \begin{equation}
    \label{lem3.1.1}
    \int_{\mathcal{B}_{R}^{+}}y^{1-2s} \Theta[U] \lesssim R^{-2}\int_{\mathcal{B}_{2R}^{+}}y^{1-2s}|\nabla_{x} U|^{2} \quad \text{for all } R > 0.
  \end{equation}
\end{lemma}
\begin{proof}
  Let $\varphi\in \m{C}_\cc^\infty(\R^{d+1})$ be a smooth function such that $\varphi|_{\m{B}_1} \equiv 1$ and $\varphi|_{\m{B}_2^\cc} \equiv 0$.
  Then \eqref{lem3.1.1} follows from Theorem~\ref{Sire-Valdinoci09} applied to $\varphi(\mathbf{x}/ R)$.
\end{proof}
\begin{lemma}
  \label{lemD3}
  Suppose $u$ is a bounded stable solution of \eqref{1}.
  For all $\eps>0$, there exist $R_0,\delta>0$ depending on $d,s,u,$ and $\eps$ such that for all $x\in\R^d$ and $R\geq R_0$, if
  \begin{equation*}
    \int_{\mathcal{B}_{2R}^{+}(x)}y^{1-2s} \Theta[U] < \delta,
  \end{equation*}
  then there exists a stable zero $a\in\zst$ such that
  \begin{equation*}
    \|u-a\|_{L^{\infty}(B_{R}(x))} < \eps.
  \end{equation*}
  In particular, if $\zst$ is empty, then there exist $R_0,\delta>0$ depending on $d,s,$ and $u$ such that for all $x\in\R^d$ and $R\geq R_0$,
  \begin{equation*}
    \int_{\mathcal{B}_{2R}^{+}(x)}y^{1-2s} \Theta[U] \geq \delta.
  \end{equation*}
\end{lemma}
\begin{proof}
  For the sake of contradiction, suppose otherwise.
  Then there exists $\eps > 0$ such that for all $k \in \N$, there exist $x^{(k)} \in \R^d$ and $R_k > 0$ such that $R_k \to \infty$ and
  \begin{equation}
    \label{small-Theta}
    \int_{\mathcal{B}_{2R_{k}}^{+}(x^{(k)})} y^{1-2s} \Theta[U] \leq \frac{1}{k},
  \end{equation}
  but for every stable zero $a\in\zst$,
  \begin{equation}
    \label{pro1eq4}
    \|u-a\|_{L^{\infty}(B_{R_{k}}(x^{(k)}))}\geq \eps.
  \end{equation}
  Recall that the range of $u$ encompasses only finitely many stable roots, so we may assume without loss of generality that $\zst$ is finite.
  Let $g$ denote the minimal gap between stable roots (with $g=\infty$ if $\abs{\zst} \leq 1$) and set
  \begin{equation*}
    \eta \coloneqq \min\{\eps/2,g/2\}.
  \end{equation*}
  Also, write $B^{(k)} \coloneqq B_{R_k}(x^{(k)})$.
  We claim that there exists $z^{(k)} \in B^{(k)}$ such that
  \begin{equation}
    \label{bad-point}
    \text{dist}\bigl(u(z^{(k)}),\zst\bigr)\geq\eta.
  \end{equation}
  Indeed, if this were false, then
  \begin{equation*}
    u(B^{(k)})
    \subset
    \bigcup_{a\in\zst}(a-\eta,a+\eta).
  \end{equation*}
  The ball $B^{(k)}$ is connected and $u$ is continuous, so its range is connected.
  Because $\eta \leq g/2$, the above intervals are disjoint.
  Therefore $u(B^{(k)})$ must lie in a single interval, contradicting \eqref{pro1eq4}.
  So \eqref{bad-point} holds.

  For each $k$, let $u_k(x) \coloneqq u(x + z^{(k)})$.
  Sending $k \to \infty$, Lemmas~\ref{boundary-reg} and \ref{limits} allow us to extract a locally uniform subsequential limit $u_\infty$ of $(u_k)_k$ that solves \eqref{1}.
  Because stability is closed under limits (Lemma~\ref{limit} below), $u_\infty$ is stable.
  Moreover, dominated convergence in the Poisson representation \eqref{fractional extension} (using $\sup_k \norm{u_k}_{L^\infty} = \norm{u}_{L^\infty} < \infty$) implies convergence of the extensions: $U_k \to U_\infty$ locally uniformly.
  In addition, $z^{(k)} \in B^{(k)}$ implies that $\m{B}_{R_k}^+(z^{(k)}) \subset \m{B}_{2R_k}^+(x^{(k)})$.
  Thus \eqref{small-Theta} yields
  \begin{equation}
    \label{smaller-Theta}
    \int_{\mathcal{B}_{R_{k}}^{+}} y^{1-2s} \Theta[U_k] \leq \frac{1}{k}.
  \end{equation}
  Sending $k \to \infty$ in \eqref{bad-point}, we see that
  \begin{equation}
    \label{bad-limit}
    \text{dist}\bigl(u_\infty(0),\zst\bigr)\geq\eta.
  \end{equation}
  Also, the identity (2.1) in \cite{SteZum98a} shows that $\Theta[V]$ is a continuous function of the first and second derivatives of $V$ where $\nab_x V \neq 0$.
  It follows from interior estimates that $\Theta[U_k] \to \Theta[U_\infty]$ pointwise in the set $\{\nab_x U_\infty \neq 0\}$.
  Thus Fatou and \eqref{smaller-Theta} yield
  \begin{equation*}
    \int_{\{\nab_x U_\infty \neq 0\}} y^{1-2s} \Theta[U_\infty] = 0.
  \end{equation*}
  Since $\Theta[U_\infty]$ is nonnegative and continuous where $\nab_x U_\infty \neq 0$ and vanishes by definition where $\nab_x U_\infty = 0$, it follows that $\Theta[U_\infty] \equiv 0$.
  Recalling that $\Theta$ is a local measure of non-one-dimensionality, \cite[Lemma 2.1]{FarinaV2010} implies that for each $y>0$ and on an arbitrary connected component of $\{\nab_x U_\infty \neq 0\}$,
  \begin{equation*}
    U_\infty(x,y)=p_y(e_y\cdot x)
  \end{equation*}
  for some $e_{y}\in S^{d-1}$ and profile $p_y \colon \R \to \R.$
  Now $U_\infty(\anon, y)$ is real analytic because it solves an elliptic equation with analytic coefficients, so unique continuation implies that the above identity holds globally, not merely on the given connected component.

  Now $S^{d-1}$ is compact, so we can extract a subsequential limit $e_0 \in S^{d-1}$ of $(e_y)_{y > 0}$ as $y \searrow 0$.
  Also, $U_\infty$ is locally uniformly continuous up to the boundary, so we can extract a further subsequential locally uniform limit $p_0$ of $(p_y)_{y>0}$.
  Because $u_\infty$ is the boundary trace of $U_\infty$, $u_\infty(x) = p_0(e_0 \cdot x)$.
  That is, $u_\infty$ is one-dimensional.
  Because $u_\infty$ is stable in $\R^d$, its profile $p_0$ is stable in $\R$.
  By Proposition~\ref{pro1}, $u_\infty$ is a constant in $\zst$, contradicting \eqref{bad-limit} and completing the proof.
\end{proof}

\subsection{Energy relations}

Recall that without loss of generality, we may assume $\zst$ is finite.
For the moment, suppose it is nonempty.
Because $f'<0$ on $\zst$, we have
\begin{equation*}
  m \coloneqq \frac{1}{2}\min_{a\in\zst}|f'(a)|>0.
\end{equation*}
Since $f'$ is continuous and $\zst$ is finite, there exists $\eps > 0$ such that
\begin{equation}
  \label{eps-0}
  f'(t)\leq-m \quad \text{whenever } \text{dist}(t, \zst)\leq\eps.
\end{equation}
If $\zst$ is empty, let $m = \eps = 1$.
Then let $\delta$ and $R_{0}$ be the positive constants in Lemma~\ref{lemD3} with the above choice of $\eps$.
Without loss of generality, we may take $R_0 \geq \sqrt{d}$.
Then the balls $B_{R_0}(\tbf{k})$ centered on the lattice $\tbf{k} \in \Z^d$ cover $\R^d$.
We now partition the centers $\tbf{k}$ into ``good'' and ``bad'' sets.
Let
\begin{equation}
  \label{good-bad}
  \begin{aligned}
    \s{G}& \coloneqq \left\{\textbf{k}\in \Z^d: ~~ \int_{\mathcal{B}_{2R_{0}}^{+}(\textbf{k})}y^{1-2s} \Theta[U] \d \mathbf{x}<\delta\right\},\\
    \s{B}&\coloneqq \left\{\textbf{k}\in \Z^d: ~~ \int_{\mathcal{B}_{2R_{0}}^{+}(\textbf{k})}y^{1-2s} \Theta[U] \d \mathbf{x}\geq \delta\right\}.
  \end{aligned}
\end{equation}
If $\zst$ is empty, then Lemma~\ref{lemD3} implies that every center is bad: $\s{B} = \Z^d$.
In either case, we define the bad region
\begin{equation*}
  \widehat{\s{B}} \coloneqq \bigcup_{\textbf{k}\in\s{B}}B_{R_{0}}(\textbf{k}).
\end{equation*}

Given $z\in\R^{d}$ and $R>0$, we define the centered quantities
\begin{equation}
  \label{integrals}
  \begin{gathered}
    K_z(R) \coloneqq \int_{\mathcal{B}_R^{+}(z)} y^{1-2s} \Theta[U], \qquad
    E_z(R) \coloneqq \int_{\mathcal{B}_{R}^{+}(z)} y^{1-2s}|\nabla_{x}U|^2,\\
    D_z(R) \coloneqq \int_{B_{R}(z)}|\nabla u|.
  \end{gathered}
\end{equation}
We also define corresponding quantities uniform over all centers:
\begin{equation}
  \label{suprema}
  K(R) \coloneqq \sup_{z\in\R^{d}}K_z(R),\qquad
  E(R) \coloneqq \sup_{z\in\R^{d}}E_z(R),\qquad
  D(R) \coloneqq \sup_{z\in\R^{d}}D_z(R).
\end{equation}
We will use the bad region to establish a collection of relationships between these quantities.
Ultimately, these will show that the bad set is empty and $D \equiv 0$, so $u$ is constant.

For each $R\geq 4R_{0}$, let
\begin{equation*}
  N(R) \coloneqq \sup_{z\in\R^{d}}\#\left[ \s{B}\cap B_R(z)\right]
\end{equation*}
be the largest number of bad centers in a ball of radius $R$, and let
\begin{equation*}
  \widehat{b}(R) \coloneqq \sup_{z\in\R^{d}}\bigl|\widehat{\s{B}}\cap B_R(z)\bigr|
\end{equation*}
be the largest volume of the bad region in a ball of radius $R$.
Since the equation \eqref{1} is translation invariant, all the estimates below hold uniformly in the center.

We now begin to relate these quantities to one another.
Lemma~\ref{lem3.1} gives
\begin{equation}
  \label{recursive relation 1}
  K(R) \lesssim R^{-2}E(2R).
\end{equation}
On the other hand, because every point $\tbf{x} \in \R^{d+1}$ is in a uniformly bounded number of balls $\m{B}_{2R_0}(\tbf{k})$, one can count the bad centers to conclude that
\begin{equation*}
  N(R) \lesssim K(2R).
\end{equation*}
Since $\widehat{\s{B}}\cap B_R(z)$ is covered by the balls $B_{R_{0}}(\textbf{k})$ with $\textbf{k}\in\s{B}\cap B_{R+R_{0}}(z)$, it follows that
\begin{equation}
  \label{recursive relation 2b}
  \widehat{b}(R) \lesssim N(2R) \lesssim K(4R)\qquad\text{for every}~R\geq2R_{0}.
\end{equation}
We also have a simple polynomial bound for $E$.
\begin{lemma}
  \label{estimate E}
  There exists a positive constant $C$ depending only on $d, s$, $\|u\|_{L^{\infty}(\R^{d})}$, and $\|\nabla u\|_{L^{\infty}(\R^{d})}$ such that
  \begin{equation}
    \label{E start}
    E(R)\leq CR^{d} \ForAll R \geq 1.
  \end{equation}
\end{lemma}
\begin{proof}
  Fix $z\in\R^{d}$.
  Since $\nabla_{x}U=P_{d, s}(\cdot, y)*\nabla u$ and $P_{d, s}(\cdot, y)$ has integral $1$, we have
  \begin{equation}
    \label{grad bound 1}
    \|\nabla_{x}U(\cdot, y)\|_{L^{\infty}(\R^{d})}\leq\|\nabla u\|_{L^{\infty}(\R^{d})}\qquad\text{for every}~y>0.
  \end{equation}
  On the other hand, writing $\nabla_{x}U=[\nabla_{x}P_{d, s}(\cdot, y)]*u$ and noting that $\nabla_{x}P_{d, s}(\cdot, y)$ has zero integral and, by scaling, its $L^{1}$-norm equals $C/y$, we obtain
  \begin{equation}
    \label{grad bound 2}
    \|\nabla_{x}U(\cdot, y)\|_{L^{\infty}(\R^{d})}\leq\frac{C}{y}\|u\|_{L^{\infty}(\R^{d})}\qquad\text{for every}~y>0.
  \end{equation}
  Combining \eqref{grad bound 1} and \eqref{grad bound 2} and permitting $C$ to change from line to line, we find
  \begin{equation*}
    |\nabla_{x}U(x, y)|\leq C\min\{1, y^{-1}\}.
  \end{equation*}
  Therefore
  \begin{equation*}
    \begin{aligned}
      E_{z}(R)\leq&\int_{0}^{R}y^{1-2s}\int_{B_{R}(z)}|\nabla_{x}U(x, y)|^{2} \d x \ds y\\
      \leq&CR^{d}\int_{0}^{R}y^{1-2s}\min\{1, y^{-2}\} \d y \leq CR^d.
    \end{aligned}
  \end{equation*}
  The constant $C$ is independent of $z$, so \eqref{E start} follows.
\end{proof}
Moreover, $D$ and $\widehat{b}$ are related by the following proposition.
\begin{proposition}
  \label{recursive close}
  There exists $C > 0$ depending on $f$, $\norm{u}_{L^\infty}$, and $\norm{\nab u}_{L^\infty}$ such that
  \begin{equation}
    \label{recursive relation 3}
    D(R) \leq C\widehat{b}(R)\qquad\text{for every}~R>0.
  \end{equation}
  In particular, by \eqref{recursive relation 2b} we have $D(R) \lesssim K(4R).$
\end{proposition}
Our proof relies on a Kato-type inequality for the gradient.
\begin{lemma}
  \label{Kato gradient}
  Assume $u$ is a bounded solution of \eqref{1} and let $q \coloneqq |\nabla u|$.
  Then, in the distributional sense,
  \begin{equation}
    \label{kato gradient}
    (-\Delta)^{s}q\leq f'(u)q\qquad\text{in}~\R^{d}.
  \end{equation}
\end{lemma}
\begin{proof}
  Differentiating \eqref{1}, the components $w_{i}=\partial_{x_{i}}u$ satisfy, classically,
  \begin{equation*}
    (-\Delta)^{s}w_{i}=f'(u)w_{i},\qquad i=1, 2, \cdots, d.
  \end{equation*}
  For $\eta>0$, let $\Phi_{\eta}(v) \coloneqq (|v|^{2}+\eta^{2})^{1/2}$ on $\R^{d}$.
  The convexity of $\Phi_{\eta}$ gives
  \begin{equation*}
    \Phi_{\eta}\bigl(\nabla u(x)\bigr)-\Phi_{\eta}\bigl(\nabla u(z)\bigr)\leq D\Phi_{\eta}\bigl(\nabla u(x)\bigr)\cdot[\nabla u(x)-\nabla u(z)].
  \end{equation*}
  We multiply both sides by $\const_{d,s}|x-z|^{-d-2s}$, integrate over $\{|x-z|>\delta'\}$, and let $\delta'\to0$.
  By Lemma~\ref{boundary-reg}, both sides converge because $\nab u \in \m{C}^{1,\al}$ with $1+\alpha>2s$.
  We thus obtain
  \begin{equation*}
    (-\Delta)^{s}\Phi_{\eta}(w)(x)\leq D\Phi_{\eta}\bigl(w(x)\bigr)\cdot(-\Delta)^{s}w(x)=f'\bigl(u(x)\bigr)\frac{|w(x)|^{2}}{(|w(x)|^{2}+\eta^{2})^{1/2}}.
  \end{equation*}
  As $\eta\to0$, $\Phi_{\eta}(w)\to q$ uniformly.
  It follows that $(-\Delta)^{s}\Phi_{\eta}(w)\to(-\Delta)^{s}q$ and $|w|^{2}(|w|^{2}+\eta^{2})^{-1/2}\to q$ as distributions.
  This proves \eqref{kato gradient}.
\end{proof}
We also make use of a general form of the maximum principle (Proposition~\ref{MP}) that holds without decay assumptions at infinity.
To keep the present argument focused, we defer its proof to Section~\ref{sec:eigenvalue}.
\begin{proof}[Proof of Proposition~\ref{recursive close}]
  Let $q = \abs{\nab u}$.
  We claim that
  \begin{equation}
    \label{mass inequality}
    [(-\Delta)^{s}+m]q\lesssim \mathbf{1}_{\widehat{\s{B}}}
  \end{equation}
  in the sense of distributions.
  Indeed, by Lemma~\ref{Kato gradient}, we have
  \begin{equation*}
    [(-\Delta)^{s}+m]q\leq[f'(u)+m]q.
  \end{equation*}
  If $x\not\in\widehat{\s{B}}$, then $x\in B_{R_{0}}(\textbf{k})$ for some $\textbf{k}\in\s{G}$.
  By the choice of $R_0$ and $\delta$ in \eqref{good-bad}, Lemma~\ref{lemD3} gives $|u(x)-a|<\eps$ for some $a\in\zst$.
  Thus by \eqref{eps-0} and $q \geq 0$,
  \begin{equation*}
    [f'\bigl(u(x)\bigr)+m]q(x)\leq0.
  \end{equation*}
  On $\widehat{\s{B}}$, we simply have
  \begin{equation*}
    [f'(u)+m]q\leq\bigl(\|f'(u)\|_{L^{\infty}(\R^{d})}+m\bigr)\|q\|_{L^{\infty}(\R^{d})} \eqqcolon C,
  \end{equation*}
  which proves \eqref{mass inequality}.

  Now let $G_m$ denote the Green function of $(-\Delta)^s + m$ and write $\h q \coloneqq C G_m \ast \tbf{1}_{\widehat{\s{B}}}$, so \eqref{mass inequality} yields
  \begin{equation}
    \label{q-hat}
    [(-\Delta)^{s}+m](q - \h q) \leq 0 \quad \text{distributionally}.
  \end{equation}
  Recalling the principal eigenvalue defined in \eqref{Rayleigh}, one can easily check that $\lambda\bigl((-\Delta)^{s}+m, \R^d\bigr) = m > 0$.
  By Proposition~\ref{MP}, \eqref{q-hat} implies that $q \leq \h q$.
  Integrating over $B_{R}(z)$ and using Tonelli's theorem, we find
  \begin{equation*}
    \int_{B_{R}(z)}q
    \leq C\int_{\R^{d}}G_{m}(y)\bigl|\widehat{\s{B}}\cap B_{R}(z-y)\bigr| \d y
    \leq C\widehat{b}(R)\int_{\R^{d}}G_{m}
    = \frac{C}{m}\widehat{b}(R).
  \end{equation*}
  In the last line, we integrate $[(-\Delta)^s + m] G_m = \delta_0$ to see that $\int_{\R^d} G_m = m^{-1}$.
  The bound is uniform in $z$, so \eqref{recursive relation 3} follows.
\end{proof}
To close this circle of estimates, we bound $E$ by $D$.
\begin{lemma}
  \label{RE}
  Let $0\leq\beta\leq d-2$ and $C_{0}>0$.
  Suppose that
  \begin{equation}
    \label{R3}
    D(R)\le C_0R^\beta \ForAll R \geq 1.
  \end{equation}
  Then there exists $C > 0$ depending on $d,s,C_0$, $\|u\|_{L^\infty}$ and $\|\nabla u\|_{L^\infty}$ such that
  \begin{equation}
    \label{R4}
    E(R)\le CR^\beta \ForAll R \geq 1.
  \end{equation}
\end{lemma}
\begin{proof}
  Let $q \coloneqq \abs{\nab u}$.
  Since $\nabla_{x}U=P_{d, s}(\cdot, y)*\nabla u$, we have
  \begin{equation}
    \label{R5}
    |\nabla_{x}U(x, y)|\leq\bigl(P_{d, s}(\cdot, y)*q\bigr)(x).
  \end{equation}
  We claim that for every $y>0$ and $z\in\R^{d}$,
  \begin{equation}
    \label{R6}
    \int_{B_R(z)}\bigl(P_{d, s}(\cdot, y)*q\bigr)(x) \d x\lesssim R^\beta.
  \end{equation}
  Indeed, using the scaling symmetry of $P_{d, s}$, the uniformity of $D$ over all centers, and \eqref{R3}, we compute
  \begin{equation*}
    \begin{aligned}
      \int_{B_R(z)}\bigl(P_{d, s}(\cdot, y)*q\bigr)(x) \d x
      =&\int_{\R^{d}}P_{d, s}(w, 1)\Bigl(\int_{B_R(z-yw)}q(\xi) \d \xi\Bigr) \d w\\
      \leq& D(R)\int_{\R^{d}}P_{d, s}(w, 1) \d w
            \lesssim R^\beta.
    \end{aligned}
  \end{equation*}

  We next claim that for every $y > 0$ and $x\in\R^{d}$,
  \begin{equation}
    \label{R7}
    \bigl(P_{d, s}(\cdot, y)*q\bigr)(x)\lesssim (y \vee 1)^{-(d - \beta)}.
  \end{equation}
  When $y \leq 1$, \eqref{mass-1} yields $\abss{P_{d, s}(\anon, y)*q} \leq \norm{q}_{L^\infty}$.
  When $y > 1$, \eqref{Poisson} yields $P_{d,s}(w,y)\lesssim y^{-d}$ for $|w|\le y$ and $P_{d,s}(w,y)\lesssim 2^{-j(d+2s)}y^{-d}$ for $2^{j}y<|w|\leq2^{j+1}y$.
  Decomposing $\R^d$ into these regions and using \eqref{R3}, we obtain
  \begin{equation*}
    \begin{aligned}
      \bigl(P_{d, s}(\cdot, y)*q\bigr)(x)
      \lesssim& y^{-d}D(y)+\sum_{j\geq0}2^{-j(d+2s)}y^{-d}D(2^{j+1}y)\\
      \lesssim& y^{\beta-d}\Bigl(1+\sum_{j\geq0}2^{j(\beta-d-2s)}\Bigr)
                \lesssim y^{\beta-d}.
    \end{aligned}
  \end{equation*}
  The series converges because $\beta\le d-2<d+2s$.

  Recall $E_z(R)$ from \eqref{integrals}.
  Since $\m{B}_R^+(z) \subset B_R(z) \times (0,R)$, \eqref{R5}, \eqref{R6}, and \eqref{R7} allow us to write
  \begin{align}
    E_z(R) &\leq \int_0^R y^{1-2s} \norm{P_{d,s}(\anon, y) \ast q}_{L^\infty} \int_{B_R(z)} \bigl(P_{d, s}(\cdot, y)*q\bigr)(x) \d x \ds y\nonumber\\
           &\lesssim R^\beta \int_0^R y^{1-2s} (y \vee 1)^{-(d - \beta)} \d y \lesssim R^\beta.\label{E-bd}
  \end{align}
  Here we use $\beta \leq d - 2$ to ensure that the exponent where $y \geq 1$ is
  \begin{equation*}
    1 - 2s - (d - \beta) \leq - 1 - 2s < -1.
  \end{equation*}
  Now \eqref{R4} follows because \eqref{E-bd} is uniform over $z$.
\end{proof}

\subsection{Classification in multiple dimensions}

Consider the integral quantities in \eqref{integrals} and \eqref{suprema}.
We have now controlled $K$ by $E$ \eqref{recursive relation 1}, $D$ by $K$ (Proposition~\ref{recursive close}), and $E$ by $D$ (Lemma~\ref{RE}).
Moreover, \eqref{recursive relation 1} shows that this cycle reduces the exponent of $R$ by $2$.
Recursing these bounds, we can thus steadily reduce the growth of all quantities, and eventually show they are zero.
\begin{proof}[Proof of Theorem~\ref{main theorem}]
  The case $d=1$ has been treated in Proposition~\ref{pro1}, so we may assume $d\geq2$.
  Combining \eqref{recursive relation 1}, \eqref{recursive relation 2b}, and \eqref{E start}, we have
  \begin{equation}
    \label{loop start}
    \widehat{b}(R) \lesssim R^{d-2}.
  \end{equation}
  This initially holds only for $R > 2R_0$, but we can include all $R \geq 1$ by enlarging the implied constant, since $\widehat{b}(R)\leq|B_{R}|$.
  We now inductively show that for every $k \in \N$ such that $d-2k+2\geq0$, there exists $C_{k} > 0$ such that
  \begin{equation}
    \label{loop}
    \widehat{b}(R)\leq C_{k} R^{d-2k}\qquad\text{for every}~R\geq1.
  \end{equation}
  For $k=1$, this is \eqref{loop start}.
  For our inductive hypothesis, suppose \eqref{loop} holds for some $k \geq 1$ satisfying $d-2k\geq0$.
  Let $\beta \coloneqq d-2k\in[0, d-2]$.
  Then Proposition~\ref{recursive close} gives
  \begin{equation*}
    D(R) \lesssim \widehat{b}(R) \lesssim R^{\beta}.
  \end{equation*}
  Thus by Lemma~\ref{RE},
  \begin{equation*}
    E(R) \lesssim R^{\beta}.
  \end{equation*}
  Finally, \eqref{recursive relation 1} and \eqref{recursive relation 2b} yield
  \begin{equation*}
    \widehat{b}(R)\lesssim R^{-2}E(8R) \lesssim R^{\beta-2} = R^{d-2(k+1)},
  \end{equation*}
  which is \eqref{loop} with $k$ replaced by $k+1$.
  This completes the induction.
  The constants may change from step to step, but they remain independent of the radius and the center, with the same fixed $\eps, m, R_{0}$ and $\delta$ throughout.

  Let $k_{0}$ be the largest integer such that $d-2k_{0}+2\geq0$.
  Then $d-2k_{0}\in\{-2, -1\}$, so \eqref{loop} yields $\widehat{b}(R) \lesssim R^{-1}$.
  Now $\widehat{b}(R)$ is a nondecreasing nonnegative quantity, so sending $R \to \infty$, we conclude that $\widehat b \equiv 0$.
  That is, there are no bad centers.
  It follows from Proposition~\ref{recursive close} that $D(R) \equiv 0$, so $\abs{\nab u} \equiv 0$ and $u$ is constant.

  Recall that every center is bad if $\zst$ is empty.
  Thus in this case, we have contradicted the very existence of a bounded stable solution.
  That is, if $f$ has no stable roots, then \eqref{1} has no bounded stable solutions.
\end{proof}

\section{Principal eigenvalue and maximum principle}
\label{sec:eigenvalue}

In this section, we collect a number of properties of the principal eigenvalue $\lambda$ defined in \eqref{Rayleigh} that will prove useful in our analysis of \eqref{main} in epigraphs.
These include maximum principles, a characterization of stability, and a fractional analogue of a ``localization inequality'' due to Lieb~\cite{Lieb83}.

\subsection{Maximum principles}

The principal eigenvalue is closely tied to the validity of the maximum principle in local elliptic equations~\cite{BerRos15}, and we establish a similar result in the fractional setting.
The following form is particularly useful because it does not require decay at infinity.

As noted in the introduction, we always assume that solutions $u$ of \eqref{main} are bounded and continuous.
It then follows from Lemma~\ref{boundary-reg} that $u$ is $H_\loc^s$ and uniformly H\"older continuous up to the boundary.
In particular, $u \in (H_\loc^s \cap \m{C})(\R^d)$.
We use this throughout the remainder of the paper without comment, and we frequently assume these properties in the statements of results.
\begin{proposition}
  \label{MP}
  Suppose $V \in L^\infty(U)$, $\lambda(\m{L},U) > 0$, and $v \in (H_\loc^s \cap \m{C})(\R^d)$ satisfies $v \leq 0$ in $U^\cc$ and $\m{L} v \leq 0$ weakly in $U$, meaning
  \begin{equation}
    \label{MP-distributional}
    \int_{\R^d} v\,[(-\Delta)^s \varphi + V \varphi] \leq 0 \quad \text{for all } 0 \leq \varphi \in \m{C}_\cc^\infty(U).
  \end{equation}
  Then $v \leq 0$ in $U$.
  If $U = \R^d$, the same holds for $v \in L^\infty(\R^d)$.
\end{proposition}
Biswas and L\Hu{o}rinczi used probabilistic methods to establish a very similar result for more general operators in bounded domains~\cite{BisLor19}.
The extension to unbounded domains seems to require new ingredients, and control at infinity is a central piece of the following proof.
\begin{proof}
  Let $\eta \in \m{C}_\cc^\infty(\R^d)$ be a smooth cutoff satisfying $0 \leq \eta \leq 1$, $\eta|_{B_1} \equiv 1$, and $\eta|_{B_2^\cc} \equiv 0$.
  Given $R > 0$, let $\eta_R(x) \coloneqq \eta(x/R)$.
  We claim that $\eta_R^2 v_+ \in H_0^s(U)$.
  It is clearly in $L^2$, so we next check that $\norms{\eta_R^2 v_+}_{\dot{H}^s} < \infty$.
  The analogue holds for $\eta_R^2 v$ since $v \in H_\loc^s$.
  The map $t \mapsto t_+$ is 1-Lipschitz and $\eta_R^2 v_+ = (\eta_R^2 v)_+$, so by \eqref{inner},
  \begin{equation}
    \label{positive-part}
    \norms{\eta_R^2 v_+}_{\dot{H}^s} \leq \norms{\eta_R^2 v}_{\dot{H}^s} < \infty.
  \end{equation}
  Finally, $\eta_R^2 v_+$ is continuous and vanishes on $U^\cc$ by hypothesis, so a cutoff argument shows that $\eta_R^2 v_+$ is an $H^s$ limit of nonnegative functions in $\m{C}_\cc^\infty(U \cap B_{3R})$.
  For future use, we note that similar reasoning yields $\eta_R v_+ \in H_0^s(U)$.
  A routine argument shows that the map $\varphi \mapsto \braket{v, \m{L} \varphi}$ extends continuously to $H^s$ limits of functions in $\m{C}_\cc^\infty(U \cap B_{3R})$, so we can use $\eta_R^2 v_+$ as a test function in \eqref{MP-distributional} to obtain
  \begin{equation}
    \label{integrate}
    \int_U [\eta_R^2 v_+ (-\Delta)^s v + V \eta_R^2 v_+^2] \leq 0.
  \end{equation}
  We write the first term as
  \begin{equation*}
    \braket{\eta_R^2 v_+, (-\Delta)^s v} = \braket{\eta_R^2 v_+, (-\Delta)^s v_+} - \braket{\eta_R^2 v_+, (-\Delta)^s v_-},
  \end{equation*}
  noting that $\braket{g, (-\Delta)^s h}$ coincides with the bilinear form $\braket{g, h}_{\dot H^s}$ from \eqref{inner}.
  Because $v_+ v_- \equiv 0$, we have
  \begin{equation*}
    \braket{\eta_R^2 v_+, (-\Delta)^s v_-} = -\const_{d,s} \int_{\R^d \times \R^d} (\eta_R^2 v_+)(x)\, v_-(z) \abs{x - z}^{-(2s+d)} \d x \ds z \leq 0
  \end{equation*}
  and hence
  \begin{equation}
    \label{split}
    \braket{\eta_R^2 v_+, (-\Delta)^s v} \geq \braket{\eta_R^2 v_+, (-\Delta)^s v_+}\eqqcolon E.
  \end{equation}
  Using the symmetry of the kernel in \eqref{fractional}, we can write
  \begin{equation}
    \label{energy}
    \begin{aligned}
      E =&\frac{\const_{d,s}}{2} \int_{\R^d \times \R^d} \frac{[(\eta_R^2 v_+)(x) - (\eta^2_R v_+)(y)][v_+(x) - v_+(y)]}{\abs{x - y}^{2s+d}} \d x \ds y\\
      =&\norm{\eta_R v_+}_{\dot{H}^s}^2 - \frac{\const_{d,s}}{2} \int_{\R^d \times \R^d} v_+(x) v_+(y) \frac{[\eta_R(x) - \eta_R(y)]^2}{\abs{x - y}^{2s+d}} \d x \ds y.
    \end{aligned}
  \end{equation}
  Next, Young's inequality and symmetry yield
  \begin{equation*}
    \frac{\const_{d,s}}{2} \int_{\R^d \times \R^d} v_+(x) v_+(y) \frac{[\eta_R(x) - \eta_R(y)]^2}{\abs{x - y}^{2s+d}} \d x \ds y \leq \int_{\R^d} I_R v_+^2,
  \end{equation*}
  where
  \begin{equation}
    \label{kernel}
    I_R(x) \coloneqq \frac{\const_{d,s}}{2} \int_{\R^d} \frac{[\eta_R(x) - \eta_R(y)]^2}{\abs{x - y}^{2s+d}} \d y.
  \end{equation}
  Returning to \eqref{energy}, we find
  \begin{equation*}
    E \geq \norm{\eta_R v_+}_{\dot{H}^s}^2 - \int_{\R^d} I_R v_+^2.
  \end{equation*}
  Using this in \eqref{split} and \eqref{integrate}, we obtain
  \begin{equation}
    \label{eq:cutoff-error}
    \braket{\eta_Rv_+, \m{L}(\eta_R v_+)} \leq \int_{\R^d} I_R v_+^2.
  \end{equation}

  At the beginning of the proof, we showed that $\eta_R v_+ \in H_0^s(U)$.
  Using it in \eqref{Rayleigh}, \eqref{eq:cutoff-error} yields
  \begin{equation*}
    \lambda(\m{L},U) \int_U \eta_R^2 v_+^2 \leq \int_{\R^d} I_R v_+^2.
  \end{equation*}
  Because $\lambda > 0$ and $\eta_R \equiv 1$ on $B_R$, we can rearrange to find
  \begin{equation}
    \label{Caccioppoli}
    \int_{B_R} v_+^2 \leq \lambda^{-1} \int_U I_R v_+^2.
  \end{equation}
  To proceed, we bound $I_R(x)$.
  Writing $x = Rx'$ and $y = Ry'$ in \eqref{kernel}, we find
  \begin{equation*}
    I_R(x) = R^{-2s} I\left(\frac{x}{R}\right) \For I(x') \coloneqq \frac{\const_{d,s}}{2} \int_{\R^d} \frac{[\eta(x') - \eta(y')]^2}{\abs{x' - y'}^{2s+d}} \ds y'.
  \end{equation*}
  Because $\eta$ is smooth and compactly supported, $I$ is bounded and decays like $\abs{x'}^{-(2s+d)}$ at infinity.
  It follows that there exists $C_{d,s} > 0$ (that may change from line to line) such that
  \begin{equation*}
    I_R(x) \leq C_{d,s}
    \begin{cases}
      R^{-2s} & \abs{x} \leq R,\\
      R^d \abs{x}^{-(2s+d)} & \abs{x} > R.
    \end{cases}
  \end{equation*}
  It now follows that
  \begin{equation*}
    \lambda^{-1} \int_U I_R v_+^2 \leq \lambda^{-1} C_{d,s} R^{-2s} \int_{B_R} v_+^2 + \lambda^{-1} C_{d,s} R^d \int_{B_R^\cc} v_+(x)^2 \abs{x}^{-(2s+d)} \d x.
  \end{equation*}
  Choosing $R > 0$ sufficiently large that $\lambda^{-1} C_{d,s} R^{-2s} \leq \frac{1}{2}$, we can absorb the first term on the right in the left of \eqref{Caccioppoli} to find
  \begin{equation}
    \label{Caccioppoli-2}
    A(R) \coloneqq \int_{B_R} v_+^2 \leq \lambda^{-1} C_{d,s} R^d \int_{B_R^\cc} v_+(x)^2 \abs{x}^{-(2s+d)} \d x.
  \end{equation}
  Integrating by parts, we can write
  \begin{equation*}
    \begin{aligned}
      \int_{B_R^\cc} v_+(x)^2 \abs{x}^{-(2s+d)} \d x = &\int_R^\infty r^{-(2s+d)} \d A(r)\\
      =&\frac{A(r)}{r^{2s+d}}\Big|_R^\infty + (2s + d) \int_R^\infty A(r) r^{-(2s+d + 1)} \d r.
    \end{aligned}
  \end{equation*}
  Because $v \in L^\infty$, $A(r) \lesssim r^d$, so $A(r)/r^{2s+d} \to 0$ as $r \to \infty$.
  It follows that
  \begin{equation*}
    \int_{B_R^\cc} v_+(x)^2 \abs{x}^{-(2s+d)} \d x \leq C_{d,s} \int_R^\infty A(r) r^{-(2s+d + 1)} \d r,
  \end{equation*}
  so \eqref{Caccioppoli-2} yields
  \begin{equation}
    \label{integral-ineq-1}
    A(R) \leq \lambda^{-1} C_{d,s} R^d \int_R^\infty A(r) r^{-(2s+d + 1)} \d r
  \end{equation}
  for all $R$ sufficiently large.
  Let $Q(r) \coloneqq A(r) r^{-d}$, which is the mean value of $v_+^2$ on $B_r$, up to a constant factor.
  Then \eqref{integral-ineq-1} becomes
  \begin{equation*}
    Q(R) \leq \lambda^{-1} C_{d,s} \int_R^\infty Q(r) r^{-(2s + 1)} \d r.
  \end{equation*}
  Let $S(R) \coloneqq \sup_{r \geq R} Q(r) \lesssim \norm{v}_{L^\infty} < \infty$.
  Then we find
  \begin{equation*}
    S(R) \lesssim R^{-2s} S(R).
  \end{equation*}
  Taking $R$ sufficiently large, we see that $S(R) = 0$.
  It follows that $v_+ \equiv 0$, as desired.
  \smallskip

  We now turn to the statement in the full space, which requires less regularity due to the absence of boundary.
  Suppose $v \in L^\infty(\R^d)$ satisfies $\m{L} v \leq 0$ weakly.
  The main point is to show that $v \in H_\loc^s$.
  Once this is accomplished, the remainder of the proof is identical.
  Continuity of $v$ is unnecessary: it was used above only to approximate $\eta_R^2 v_+$ and $\eta_R v_+$ by functions in $\m{C}_\cc^\infty(U),$ which is automatic when $U = \R^d$ because $H_0^s(\R^d) = H^s(\R^d)$.

  Let $M \coloneqq \norm{v}_{L^\infty}$ and $F \coloneqq -Vv \in L^\infty$, so that $(-\Delta)^s v \leq F$ in distributions.
  Let $\rho_\eps$ be a symmetric nonnegative mollifier and set $v_\eps \coloneqq \rho_\eps * v$ and $F_\eps \coloneqq \rho_\eps * F$.
  Testing \eqref{MP-distributional} against $\rho_\eps * \varphi \geq 0$, we find $(-\Delta)^s v_\eps \leq F_\eps$ in distributions.
  Because $v_\eps$ is smooth with bounded derivatives, $(-\Delta)^s v_\eps$ is continuous and the inequality holds pointwise.
  Let $w_\eps \coloneqq v_\eps + M \in [0, 2M]$, so that $(-\Delta)^s w_\eps = (-\Delta)^s v_\eps$.
  Fix $\psi \in \m{C}_\cc^\infty(\R^d)$ and multiply by $\psi^2 w_\eps \geq 0$.
  Following \eqref{energy}, we obtain
  \begin{align*}
    \norm{\psi w_\eps}_{\dot H^s}^2 - \frac{\const_{d,s}}{2} \int_{\R^d \times \R^d} w_\eps(x) w_\eps(z) \frac{[\psi(x) - \psi(z)]^2}{\abs{x - z}^{2s+d}} &\leq \int_{\R^d} \psi^2 w_\eps F_\eps\\
                                                                                                                                                          &\leq 2M \norm{F}_{L^\infty} \norm{\psi}_{L^2}^2.
  \end{align*}
  The integral on the left is at most $4M^2 \norm{\psi}_{\dot H^s}^2$, so $\norm{\psi w_\eps}_{\dot H^s}$ is uniformly bounded in~$\eps$.
  Since $w_\eps \to v + M$ a.e.\ along a subsequence, Fatou's lemma yields $\psi (v + M) \in \dot H^s$, and hence $\psi v \in \dot H^s$.
  Thus $v \in H_\loc^s$.
  As noted earlier, this completes the proof.
\end{proof}
Our proof of Theorem~\ref{main theorem2} relies on the moving plane method, which makes use of odd reflections of solutions through planes.
It is thus natural to develop a maximum principle in spaces of odd functions, an insight of Jarohs and Weth~\cite{JarWet16} that has since been used in, e.g., \cite{CheLiLi17}.
We take this approach with the $\lambda$-based maximum principle established above.
\begin{corollary}
  \label{MP-odd}
  Let $u \in (H_\loc^s \cap \m{C})(\R^d)$ be odd in $y$, so $u(x',-y) = -u(x',y)$.
  Let $U \subset \bar{\R}_+^d$ be relatively open and suppose $\lambda(\m{L},U) > 0$, $\m{L} u \leq 0$ weakly in $U$ as in \eqref{MP-distributional}, and $u \leq 0$ in $\R_+^d \setminus U$.
  Then $u \leq 0$ in $U$.
\end{corollary}
\begin{proof}
  Write $\H \coloneqq \R_+^d$.
  Let $U' \coloneqq \{u > 0\} \cap U$ and $v \coloneqq u \tbf{1}_{U'} = (u \tbf{1}_\H)_+ \geq 0$.
  Then $v \in L^\infty$ and the oddness of $u$ ensures that $v$ is continuous.
  We further claim that $v \in H_\loc^s$.
  To see this, fix $\varphi \in \m{C}_\cc^\infty(\R^d)$ and let $\eta \in \m{C}_\cc^\infty(\R^d)$ be a nonnegative cutoff that is even in $y$ and $1$ on $\supp \varphi$.
  Then (3.5) in the proof of \cite[Lemma~3.2]{JarWet16} ensures that $\eta u \tbf{1}_\H \in H^s$, and the argument leading to \eqref{positive-part} yields $\eta v \in H^s$.
  Multiplication by $\varphi$ preserves $H^s$, so $\varphi \eta v = \varphi v \in H^s$ and $v \in H_\loc^s$, as claimed.

  We next claim that $v$ satisfies the hypotheses of Proposition~\ref{MP}.
  We have just checked the function spaces, $v = 0 \leq 0$ outside $U'$, and $\lambda(\m{L},U') \geq \lambda(\m{L},U) > 0$, so it remains to check that $\m{L} v \leq 0$ weakly in $U'$.
  Writing $x = (x',y),$ let $\tau$ denote the reflection $(x',y) \mapsto (x',-y)$ and define its action on functions through composition: $\tau f = f \circ \tau$.
  Let $w \coloneqq -u \tbf{1}_{\H \setminus U'}$, which is nonnegative because $u \leq 0$ in $\H \setminus U'$.
  Then $u = v - w$ in $\H$, so the oddness of $u$ yields
  \begin{equation*}
    u = v - \tau v - w + \tau w \quad \text{a.e.\ in } \R^d.
  \end{equation*}
  Because $u$ is continuous and odd, it vanishes on $\partial \H$, so $U'$ is an open subset of $\H$.
  Fix $0 \leq \varphi \in \m{C}_\cc^\infty(U')$.
  Then $\varphi$ is an admissible test function for $u$ in $U$, and $u = v$ on $\supp \varphi$, so
  \begin{equation}
    \label{decomp}
    \int_{\R^d} v\,[(-\Delta)^s \varphi + V \varphi] \leq \int_{\R^d} (\tau v + w - \tau w)\,(-\Delta)^s \varphi.
  \end{equation}
  We claim that the right side is nonpositive.
  The functions $\tau v$, $w$, and $\tau w$ are bounded and vanish on $U'$, which contains a neighborhood of $\supp \varphi$.
  For $x$ outside this neighborhood, \eqref{fractional} gives
  \begin{equation*}
    (-\Delta)^s \varphi(x) = -\const_{d,s} \int_{\R^d} \frac{\varphi(z)}{\abs{x - z}^{2s+d}} \d z \leq 0,
  \end{equation*}
  and this decays like $\abs{x}^{-(2s+d)}$ at infinity, so all the following integrals are well defined.
  Since $\tau v \geq 0$, we have $\int_{\R^d} \tau v\, (-\Delta)^s \varphi \leq 0$.
  Next, changing variables $x \mapsto \tau x$ in the $\tau w$ term, we find
  \begin{equation*}
    \begin{aligned}
      &\int_{\R^d} (w - \tau w)\,(-\Delta)^s \varphi\\
      &\hspace{1em}= -\const_{d,s} \int_{\H \setminus U'} w(x) \int_{\H} \varphi(z) \left(\abs{x - z}^{-(2s+d)} - \abs{\tau x - z}^{-(2s+d)}\right) \d z \d x.
    \end{aligned}
  \end{equation*}
  For $x,z \in \H$, $\abs{x - z} < \abs{\tau x - z}$.
  Since $w, \varphi \geq 0$, the right side is nonpositive.
  Collecting these bounds in \eqref{decomp}, we see that $\m{L} v \leq 0$ weakly in $U'$.
  By Proposition~\ref{MP}, $v \leq 0$ in $U'$ (which is thus empty) and $u \leq 0$ in $U$.
\end{proof}

\subsection{Stability and limits}

We next record a standard characterization of stability.
\begin{lemma}
  \label{sub-stable}
  Suppose $V \in L^\infty(U)$ and there exists a function $v \colon \R^d \to [0, \infty)$ such that $\int_{\R^d} \frac{v(x)}{(1+|x|)^{2s + d}} < \infty$, $v|_U$ is continuous and positive, $\norm{\psi v}_{\dot H^s} < \infty$ for every $\psi \in \m{C}_\cc^\infty(U)$, and $\m{L}v \geq 0$ weakly in $U$ as in \eqref{MP-distributional}.
  Then $\lambda(\m{L},U) \geq 0$.
\end{lemma}
\begin{proof}
  Fix $\eps > 0$ and take $\psi \in \m{C}_\cc^\infty(U)$ such that $\norm{\psi}_{L^2} = 1$ and
  \begin{equation}
    \label{eigenvalue-approx}
    \braket{\m{L}\psi, \psi} \leq \lambda(\m{L},U) + \eps.
  \end{equation}
  In the following, we make the convention that $\psi^2/v = 0$ where $\psi = 0$.
  By the fractional Picone inequality, \cite[Proposition~4.2]{BraFra14},
  \begin{equation*}
    [v(x) - v(y)]\left[\frac{\psi(x)^2}{v(x)} - \frac{\psi(y)^2}{v(y)}\right] \leq \absb{\abs{\psi(x)} - \abs{\psi(y)}}^2 \leq \abs{\psi(x) - \psi(y)}^2.
  \end{equation*}
  It follows that
  \begin{equation*}
    \begin{aligned}
      \braket{(-\Delta)^s \psi, \psi} &\geq \frac{\const_{d,s}}{2} \int_{\R^d \times \R^d} [v(x) - v(y)]\left[\frac{\psi(x)^2}{v(x)} - \frac{\psi(y)^2}{v(y)}\right] \abs{x - y}^{-(2s+d)} \d x \ds y\\
                                      &= \braket{(-\Delta)^s v, \psi^2/v}.
    \end{aligned}
  \end{equation*}
  Because $\psi$ is compactly supported in $U$, $v|_U > 0$, and $\norm{\chi v}_{\dot H^s} < \infty$ for every $\chi \in \m{C}_\cc^\infty(U)$, one can check that $\psi^2/v \in H_0^s(U)$.
  Then a routine approximation argument allows us to use $\psi^2/v$ as a test function in the weak inequality $\m{L}v \geq 0$.
  Including the potential $V$, we find
  \begin{equation*}
    \braket{\m{L}\psi, \psi} \geq \braket{\m{L}v, \psi^2/v} \geq 0.
  \end{equation*}
  By \eqref{eigenvalue-approx}, $\lambda(\m{L},U) \geq -\eps$.
  Because $\eps > 0$ was arbitrary, the lemma follows.
\end{proof}
Our argument routinely extracts locally uniform subsequential limits, and we wish to pass stability through such limits.
This follows from the upper semicontinuity of the principal eigenvalue $\lambda$, which is well known in local problems.
For the sake of completeness, we provide a proof in our fractional setting.
\begin{lemma}
  \label{limit}
  Let $(U_n)_{n \in \N}$ be a sequence of open sets with potentials $V_n \in L^\infty(U_n)$.
  Let $U$ be an open set with a potential $V \in L^\infty(U)$ such that for every $K \Subset U$ and $\delta > 0$, there exists $N(K,\delta) \in \N$ such that for all $n \geq N$, $K \subset U_n$ and $V \geq V_n - \delta$ in $K$.
  Then
  \begin{equation*}
    \lambda(\m{L}, U) \geq \limsup_{n \to \infty} \lambda(\m{L}_n,U_n).
  \end{equation*}
\end{lemma}
\begin{proof}
  Fix $\eps > 0$ and take $\psi \in \m{C}_\cc^\infty(U)$ such that $\norm{\psi}_{L^2} = 1$ and \eqref{eigenvalue-approx} holds.
  By hypothesis with $K = \supp \psi$ and $\delta = \eps$, there exists $N \in \N$ such that for all $n \geq N$, $\supp \psi \subset U_n$ and
  \begin{equation*}
    V \geq V_n - \eps \quad \text{in } \supp \psi.
  \end{equation*}
  Thus $\psi$ is an admissible test function for $\lambda(\m{L}_n, U_n)$, and
  \begin{equation*}
    \braket{\m{L}_n\psi, \psi} \leq \braket{\m{L}\psi, \psi} + \eps.
  \end{equation*}
  Combining this with \eqref{Rayleigh} and \eqref{eigenvalue-approx}, we see that
  \begin{equation*}
    \lambda(\m{L}_n, U_n) \leq \lambda(\m{L},U) + 2\eps \quad \text{for all } n \geq N.
  \end{equation*}
  Since $\eps > 0$ was arbitrary, the lemma follows.
\end{proof}

\subsection{Localization inequality}

Our study of \eqref{main} requires understanding the principal eigenvalue $\lambda$ in unbounded domains $U$.
This is an important technical challenge, as it is much simpler to constrain $\lambda$ in a bounded domain.
We make use of a link between the two, which shows that $\lambda(\m{L},U)$ can be approximated by bounded truncations $\lambda\bigl(\m{L},U \cap B_R(x)\bigr)$.
In the local setting, this is a deep result of Lieb~\cite{Lieb83}.
Here we state a fractional variant with potential:
\begin{theorem}
  \label{Lieb}
  Let $V \in L^\infty(U)$.
  Then for all $R > 0$,
  \begin{equation}
    \label{Lieb-ineq}
    \inf_{x \in \R^d} \lambda\bigl(\m{L}, U \cap B_R(x)\bigr) \leq \lambda(\m{L},U) + \lambda\bigl((-\Delta)^{s}, B_R\bigr).
  \end{equation}
\end{theorem}
The original result of Lieb~\cite{Lieb83} treats the local problem without potential, so $\m{L} = -\Delta$.
The first two authors have extended this to operators with potential in~\cite{BerGra26}, and Duong and Nguyen pioneered a fractional version~\cite{DuoNgu23}.
The proof of Theorem~\ref{Lieb} is an immediate combination of these two refinements, which we do not reproduce.

To apply \eqref{Lieb-ineq}, we observe that
\begin{equation*}
  \lambda(\m{L},U) \leq \lambda\bigl(\m{L}, U \cap B_R(x)\bigr)
\end{equation*}
and by scaling,
\begin{equation*}
  \lambda\bigl((-\Delta)^{s}, B_R\bigr) = \lambda\bigl((-\Delta)^{s}, B_1\bigr) R^{-2s}.
\end{equation*}
It follows that
\begin{equation*}
  \lambda(\m{L},U) = \inf_{x \in \R^d} \lambda\bigl(\m{L}, U \cap B_R(x)\bigr) + \m{O}(R^{-2s}).
\end{equation*}
Thus the principal eigenvalue can be approximated to accuracy $R^{-2s}$ by studying ``scale $R$ windows'' $U \cap B_R(x)$.

Within such windows, we claim that $\lambda$ is continuous in the potential $V$ near $V = 0$.
The following is a variation on Lemma~2.1 in~\cite{BerGraWei26}.
\begin{lemma}
  \label{cont-in-V}
  Let $q \in [1, \infty)$ satisfy $q > d/2s$.
  There exists a constant $C(d,s,q) > 0$ such that if $V \in L^\infty$ and
  \begin{equation*}
    \norm{V}_{L^q(B_1)} \leq C^{-1},
  \end{equation*}
  then
  \begin{equation}
    \label{cont-in-V-ineq}
    -C \norm{V}_{L^q(B_1)} \leq \lambda\bigl((-\Delta)^s + V, B_1\bigr) - \lambda\bigl((-\Delta)^s, B_1\bigr) \leq C \norm{V}_{L^1(B_1)}.
  \end{equation}
\end{lemma}
\begin{proof}
  In a smooth bounded domain like $B_1$, $\m{L}$ has a principal eigenfunction in $H_0^s$ that extremizes \eqref{Rayleigh}.
  Given a potential $W$, let $\varphi_W$ denote the principal eigenfunction of $(-\Delta)^s + W$ in $B_1$, normalized by $\varphi_W > 0$ and $\norm{\varphi_W}_{L^2} = 1$.

  Using $\varphi_0 \in H_0^s(B_1)$ as a test function in the Rayleigh quotient \eqref{Rayleigh} for $\lambda_V$, we find
  \begin{equation*}
    \lambda_V \leq \lambda_0 + \int_{B_1} V \varphi_0^2 \leq \lambda_0 + \norm{\varphi_0}_{L^\infty}^2 \norm{V}_{L^1}.
  \end{equation*}
  Here we have used the normalization $\norm{\varphi_0}_{L^2} = 1$ and the identity $\lambda_0 = \norm{\varphi_0}_{\dot H^s}^2$.
  This proves the upper bound in \eqref{cont-in-V-ineq} with $C = \norm{\varphi_0}_{L^\infty}^2$.

  To show the lower bound, we define
  \begin{equation}
    \label{Lieb-energy}
    D \coloneqq \norm{\varphi_V}_{\dot{H}^s}^2 \geq \lambda_0,
  \end{equation}
  so by the normalization $\norm{\varphi_V}_{L^2(B_1)} = 1$, \eqref{Rayleigh} becomes
  \begin{equation}
    \label{Rayleigh-equality}
    \lambda_V = D + \int_{B_1} V \varphi_V^2.
  \end{equation}
  Let $p \coloneqq 2q/(q - 1) \in (2, \infty]$.
  We claim that there exists $C_{\mathrm{S}}(d,s,q) > 0$ such that
  \begin{equation}
    \label{Sobolev}
    \norm{\varphi}_{L^p(B_1)}^2 \leq C_{\mathrm{S}} \norm{\varphi}_{\dot H^s}^2 \quad \text{for all } \varphi \in H_0^s(B_1).
  \end{equation}
  If $d > 2s$, the hypothesis $q > d/2s$ implies that $p < 2d/(d-2s)$, so \eqref{Sobolev} follows from the Sobolev inequality and H\"older's inequality on $B_1$.
  If $d \leq 2s$, then $d = 1$ and $s \geq 1/2$.
  The embedding $H^s(\R) \hookrightarrow L^p(\R)$ holds for all $p < \infty$ when $s = 1/2$ and for $p = \infty$ when $s > 1/2$.
  Moreover, $p = \infty$ only if $q = 1$, in which case $q > d/2s$ forces $s > 1/2$.
  Finally, \eqref{Rayleigh} yields $\norm{\varphi}_{L^2}^2 \leq \lambda_0^{-1} \norm{\varphi}_{\dot H^s}^2$ for $\varphi \in H_0^s(B_1)$, so $\norm{\varphi}_{\dot H^s}$ controls the full $H^s$ norm, and \eqref{Sobolev} follows.

  Combining \eqref{Sobolev} with H\"older's inequality, we find
  \begin{equation}
    \label{Holder}
    \abs{\int_{B_1} V \varphi_V^2} \leq \norm{V}_{L^q} \norm{\varphi_V}_{L^p}^2 \leq C_{\mathrm{S}} D \norm{V}_{L^q}.
  \end{equation}
  Now suppose $\norm{V}_{L^q} \leq C_{\mathrm{S}}^{-1}$.
  Using \eqref{Holder} in \eqref{Rayleigh-equality}, \eqref{Lieb-energy} then yields
  \begin{equation*}
    \lambda_V \geq (1 - C_{\mathrm{S}} \norm{V}_{L^q}) D \geq (1 - C_{\mathrm{S}} \norm{V}_{L^q}) \lambda_0.
  \end{equation*}
  Rearranging,
  \begin{equation*}
    \lambda_V - \lambda_0 \geq - C_{\mathrm{S}} \lambda_0 \norm{V}_{L^q}.
  \end{equation*}
  This confirms the left side of \eqref{cont-in-V-ineq} with $C = C_{\mathrm{S}} \lambda_0$.
\end{proof}
Together, Theorem~\ref{Lieb} and Lemma~\ref{cont-in-V} allow us to show that bounded potentials in $\R^d$ supported in ``locally sparse'' sets are perturbative.
The following is similar to Corollary~2.2 in \cite{BerGraWei26}.
\begin{lemma}
  \label{sparse}
  For all $s \in (0, 1)$, $a \in \R$, and $\eps > 0$, there exists $\eta(d,s,\abs{a},\eps) > 0$ such that the following holds.
  If $S \subset \R^d$ is a Borel set whose Lebesgue measure in every unit ball is at most $\eta$, then
  \begin{equation*}
    \absb{\lambda\big((-\Delta)^s + a \tbf{1}_S,\R^d\big)} \leq \eps.
  \end{equation*}
\end{lemma}
\begin{proof}
  We first choose $R(d,s,\eps) > 0$ so that
  \begin{equation}
    \label{radius}
    \lambda\bigl((-\Delta)^s, B_R\bigr) = \lambda\bigl((-\Delta)^s, B_1\bigr) R^{-2s} = \frac{\eps}{4}.
  \end{equation}
  Let $V \coloneqq a \tbf{1}_S$ and $\m{L} \coloneqq (-\Delta)^s + V$.
  Then by \eqref{Lieb-ineq} in Theorem~\ref{Lieb}, there exists $x \in \R^d$ such that
  \begin{equation*}
    \absb{\lambda(\m{L}, \R^d) - \lambda\bigl(\m{L},B_R(x)\bigr)} \leq \frac{\eps}{2}.
  \end{equation*}
  To control $\lambda\bigl(\m{L},B_R(x)\bigr)$, we scale Lemma~\ref{cont-in-V} by $R$.
  Fix $q \coloneqq 1 + d/2s$, so that $q \geq 1$ and $q > d/2s$, and let $C(d,s)$ denote the constant in Lemma~\ref{cont-in-V}.
  Given $x \in \R^d$, define $V_{R,x}(z) \coloneqq R^{2s} V(x + Rz)$, so that by scaling,
  \begin{equation*}
    \lambda\bigl(\m{L},B_R(x)\bigr) = R^{-2s} \lambda\bigl((-\Delta)^s + V_{R,x}, B_1\bigr) \And \norms{V_{R,x}}_{L^q(B_1)} = R^{2s - d/q} \norm{V}_{L^q(B_R(x))}.
  \end{equation*}
  Using H\"older's inequality to bound the $L^1$ norm in the upper bound of \eqref{cont-in-V-ineq} by the $L^q$ norm, we find
  \begin{equation}
    \label{scaled-cont}
    \absb{\lambda\bigl(\m{L},B_R(x)\bigr) - \lambda\bigl((-\Delta)^s, B_R\bigr)} \leq C' R^{-2s} \norms{V_{R,x}}_{L^q(B_1)} = C' R^{-d/q} \norm{V}_{L^q(B_R(x))}
  \end{equation}
  for some $C'(d,s) > 0$, provided
  \begin{equation}
    \label{small-potential}
    \norms{V_{R,x}}_{L^q(B_1)} \leq C^{-1}.
  \end{equation}
  We can cover $B_R(x)$ by $N(d,R)$ unit balls, so for the potential $V = a \tbf{1}_S$, our hypothesis on $S$ yields
  \begin{equation*}
    \norm{V}_{L^q(B_R(x))} = \abs{a} \abs{S \cap B_R(x)}^{1/q} \leq \abs{a} (N \eta)^{1/q} \quad \text{for all } x \in \R^d.
  \end{equation*}
  Because $R$ depends only on $d$, $s$, and $\eps$, we can choose $\eta(d,s,\abs{a},\eps) > 0$ so that \eqref{small-potential} holds and
  \begin{equation*}
   C' R^{-d/q} \norm{V}_{L^q(B_R(x))} \leq C' R^{-d/q} \abs{a} (N \eta)^{1/q} \leq \frac{\eps}{4}.
  \end{equation*}
  The lemma now follows from \eqref{radius}--\eqref{scaled-cont} and the triangle inequality.
\end{proof}

\section{Monotonicity and uniqueness in epigraphs}
\label{sec:epigraphs}

We now begin our study of \eqref{main}, first in general epigraphs and then in those bounded from below.

\subsection{General epigraphs}

In general epigraphs, we focus on bistable nonlinearities.
We construct a positive solution that converges to $1$ in the interior, and then show that it is unique in this class, monotone, stable, and maximal.
Throughout, we use the following terminology:
\begin{definition}
  Given $a \in \R$, a function $w \colon \Omega \to \R$ ``converges to $a$ in the interior'' if $w \to a$ uniformly as $\delta_\Omega \to \infty$, meaning
  \begin{equation*}
    \lim_{L \to \infty} \sup\big\{\abs{w(x) - a} : \delta_\Omega(x) \geq L\big\} = 0.
  \end{equation*}
\end{definition}
We begin with an existence result in more general domains.
\begin{proposition}
  \label{existence}
  If $f$ satisfies \ref{hyp:bistable} and a uniformly Lipschitz domain $\Omega$ contains arbitrarily large balls, then \eqref{main} admits a positive bounded solution that converges to $1$ in the interior.
\end{proposition}
\begin{proof}
  The essential point is the construction of a family of subsolutions that converge to $1$ in the interior.
  Consider \eqref{main} in the ball $B_R$.
  We claim there is a nontrivial solution provided $R$ is sufficiently large.
  Let $f_0 \coloneqq f \tbf{1}_{[0,1]}$ and define $F(t) \coloneqq \int_0^t f_0(r) \d r$, which is uniformly bounded.
  We solve \eqref{main} with $f_0$ in place of $f$ and then show the replacement is irrelevant.
  We use the variational characterization: solutions are critical points of the functional
  \begin{equation}
    \label{variation}
    J_R(\varphi) \coloneqq \frac{1}{2} \norm{\varphi}_{\dot{H}^s}^2 - \int_{B_R} F(\varphi) \For \varphi \in H_0^s(B_R).
  \end{equation}
  Using the compactness of $H_0^s(B_R)$ in $L^2(B_R)$, a standard direct-method argument shows that $J_R$ has a minimizer $u_R$ that satisfies \eqref{main} weakly.

  We claim $u_R$ takes values in $[0,1]$.
  Because $f_0|_{(-\infty,0)} \equiv 0$, we can integrate \eqref{main} against $(u_R)_-$ to conclude that
  \begin{equation*}
    0 = \int_{\R^d} (u_R)_- (-\Delta)^s (-u_R) = \norm{(u_R)_-}_{\dot{H}^s}^2 - \int_{\R^d} (u_R)_- (-\Delta)^s (u_R)_+ \geq \norm{(u_R)_-}_{\dot{H}^s}^2
  \end{equation*}
  because the positive and negative parts of $u_R$ are each nonnegative and have disjoint supports.
  Because $(u_R)_- \equiv 0$ in $B_R^\cc$, it follows that $(u_R)_- \equiv 0$, i.e., $u_R \geq 0$.
  Testing against $(u_R - 1)_+$, a similar argument implies that $u_R \leq 1$, so indeed $u_R$ takes values in $[0,1]$.
  Thus the truncation of $f$ to $f_0$ has no effect, and $u_R$ satisfies \eqref{main} with the original nonlinearity $f$.

  It is still possible that $u_R = 0$, and indeed this is the case for small $R$.
  We rule this out for large $R$ by constructing an alternative with lower energy.
  Let $\varphi$ be a radially symmetric function that is identically $1$ in $B_{R-1}$, $0$ in $B_R^\cc$, and transitions linearly in $r$ in the intermediate annulus $A \coloneqq B_R \setminus B_{R-1}$.
  By the unbalanced hypothesis in \ref{hyp:bistable}, $F(1) > 0$.
  It follows that
  \begin{equation}
    \label{eq:nonlinear-mass}
    \int_{B_R} F(\varphi) = F(1) |B_R| - \m{O}(R^{d-1}).
  \end{equation}
  Now consider the homogeneous Sobolev norm
  \begin{equation*}
    \norm{\varphi}_{\dot{H}^s}^2 = \frac{\const_{d,s}}{2} \int_{\R^d \times \R^d} \frac{\abs{\varphi(x) - \varphi(z)}^2}{\abs{x - z}^{2s + d}} \d x \ds z.
  \end{equation*}
  When $\abs{x} \in [R-1, R]$, we use the bound $\abs{\varphi(x) - \varphi(z)} \leq \abs{x - z} \wedge 1$ to obtain
  \begin{align*}
    \int_{A \times \R^d} \frac{\abs{\varphi(x) - \varphi(z)}^2}{\abs{x - z}^{2s + d}} \d z \ds x &\leq \int_{A \times \R^d} \frac{\abs{x - z}^2 \wedge 1}{\abs{x - z}^{2s + d}} \d z \ds x\\
                                                                                                 &\lesssim \abs{A} \lesssim R^{d-1} \ll R^d.
  \end{align*}
  The same holds for $\abs{z} \in [R-1,R]$ by symmetry, so we are left considering pairs $(x,z)$ in which neither lies in the annulus $A$.
  These only contribute when one is in $B_{R-1}$ and one in $B_R^\cc$.
  By symmetry, we may assume $x$ is the first and $z$ the second, leaving us to bound
  \begin{equation*}
    I \coloneqq \int_{B_{R-1}} \int_{B_R^\cc} \abs{x - z}^{-(2s + d)} \d z \ds x.
  \end{equation*}
  For such pairs, $\abs{x - z} \geq R - \abs{x}$, so
  \begin{equation*}
    \int_{B_R^\cc} \abs{x - z}^{-(2s + d)} \d z \lesssim \int_{R - \abs{x}}^\infty r^{-(2s+1)} \d r \lesssim (R - \abs{x})^{-2s}.
  \end{equation*}
  Thus
  \begin{align*}
    I \lesssim \int_0^{R-1} (R - r)^{-2s} r^{d-1} \d r &\lesssim R^{-2s} \int_0^{R/2} r^{d-1} \d r + R^{d-1} \int_1^{R/2} r^{-2s} \d r\\
                                                       &\lesssim (\log R) R^{d - (2s) \wedge 1} \ll R^d.
  \end{align*}
  Collecting our two contributions to $\norm{\varphi}_{\dot{H}^s}^2$ and comparing with \eqref{eq:nonlinear-mass}, we see that
  \begin{equation}
    \label{eq:minimizer}
    J_R(u_R) = \min J_R \leq J_R(\varphi) \leq -F(1)\abs{B_R} + \smallO(R^d).
  \end{equation}
  The right side is negative for large $R$, which implies the minimizer $u_R$ is nontrivial.
  In addition, the bistable hypothesis \ref{hyp:bistable} ensures that $F$ achieves its unique maximum at $1$.
  Using \eqref{variation} and rearranging \eqref{eq:minimizer}, we find
  \begin{equation*}
    \dashint_{B_R} F(u_R) = F(1) + \smallO(1).
  \end{equation*}
  Thus $u_R$ is near $1$ on most of its domain, and in particular
  \begin{equation}
    \label{eq:minimizer-to-1}
    \max u_R \to 1 \As R \to \infty.
  \end{equation}

  We now consider the family of translated functions $u_R(\anon - z)$.
  Call a pair $(R,z)$ \emph{admissible} if $B_R(z) \subset \Omega$, or equivalently if $\delta_\Omega(z) \geq R$.
  Given $x \in \Omega$, let
  \begin{equation}
    \label{eq:supremum-sup}
    v(x) \coloneqq \sup\{u_R(x - z) : (R,z) \text{ is admissible}\}.
  \end{equation}
  We claim that $v \to 1$ as $\delta_\Omega \to \infty$.
  To see this, fix $\eta \in (0,1)$ and use \eqref{eq:minimizer-to-1} to choose $R_\eta$ such that $\max u_{R_\eta} \geq \eta$.
  Then if $\delta_\Omega(x) \geq 2R_\eta$, there is an admissible translate of $u_{R_\eta}$ that is maximized at $x$.
  This translate is one of the family in \eqref{eq:supremum-sup}, so
  \begin{equation*}
    v(x) \geq \max u_{R_\eta} \geq \eta.
  \end{equation*}
  That is, $v \geq \eta$ where $\delta_\Omega \geq 2R_\eta$, proving the claim.

  Now, if $(R,z)$ is admissible, $u_R(\anon - z)$ is a subsolution of \eqref{main} in the encompassing domain $\Omega$.
  Using this, we will construct a solution $u$ of \eqref{main} satisfying $u_R(\anon - z) \leq u \leq 1$ for every admissible $(R,z)$.
  Let $(D_k)_{k \in \N}$ be an increasing exhaustion of $\Omega$ by bounded Lipschitz domains $D_k \supset \Omega \cap B_k$.
  We first construct a certain solution of \eqref{main} in $D_k$ and then send $k \to \infty$ to obtain a suitable solution $u$ in $\Omega$.
  Let $K \coloneqq \Lip f|_{[0,1]}$ and $w_0^{(k)} \coloneqq \tbf{1}_{D_k}.$
  We then iteratively let $w_{j+1}^{(k)}$ satisfy the equation
  \begin{equation}
    \label{iteration}
    \begin{cases}
      [(-\Delta)^s + K] w_{j+1}^{(k)} = f(w_j^{(k)}) + Kw_j^{(k)} & \text{in } D_k,\\
      w_{j+1}^{(k)} = 0 & \text{in } D_k^\cc.
    \end{cases}
  \end{equation}
  Because $(-\Delta)^s + K$ is coercive and $D_k$ is bounded, a unique solution $w_{j+1}^{(k)}$ exists by Lax--Milgram.
  The functions $0$ and $1$ are sub- and supersolutions for the $j=0$ case of \eqref{iteration}, so $0 \leq w_1^{(k)} \leq \tbf{1}_{D_k} = w_0^{(k)}$ by the maximum principle in a bounded domain.
  The choice of $K$ ensures that the map $t \mapsto f(t) + Kt$ is nondecreasing, so it inductively follows that $0$ is a subsolution and $w_j^{(k)}$ is a supersolution for \eqref{iteration}, and hence $0 \leq w_{j+1}^{(k)} \leq w_j^{(k)}$.
  That is, the sequence $(w_j^{(k)})_j$ is monotone and bounded from below and thus has a pointwise limit
  \begin{equation*}
    u_k \coloneqq \lim_{j \to \infty} w_j^{(k)}.
  \end{equation*}
  Regularity up to the boundary from \cite[Proposition~2.6.9]{FerReaRosOto24} implies that $u_k$ is continuous and the limit is uniform.
  By Lemma~\ref{limits}, $u_k$ solves \eqref{main} in $D_k$.
  Suppose $B_R(z) \subset D_k$, so that $u_R(\anon - z)$ is a subsolution of \eqref{main}.
  Then induction shows that $w_j^{(k)} \geq u_R(\anon - z)$ for all $j$, so the same holds for $u_k$.

  We now send $k \to \infty$.
  Inducting, the maximum principle yields $w_j^{(k+1)} \geq w_j^{(k)}$.
  Thus this order passes to the limit: $u_{k+1} \geq u_k$, and the sequence $(u_k)_k$ is monotone.
  In addition, we have $u_k \leq 1$ for all $k$, and for every admissible $(R,z)$, $B_R(z) \subset D_k$ for sufficiently large $k$, and then $u_k \geq u_R(\anon - z)$.
  Sending $k \to \infty$ and using Lemmas~\ref{boundary-reg} and \ref{limits}, it follows that $(u_k)_k$ has a limit $u$ solving \eqref{main} and satisfying
  \begin{equation*}
    u_R(\anon - z) \leq u \leq 1 \quad \text{for every admissible } (R,z).
  \end{equation*}
  It follows that $u \geq v$ defined in \eqref{eq:supremum-sup}, and because $v \to 1$ in the interior, the same holds for $u$.
  The strong maximum principle implies $u > 0$ in $\Omega$, so this $u$ completes the proof.
\end{proof}
For the sake of completeness, we also show the nonexistence of positive solutions if $\int_0^1 f < 0$.
\begin{lemma}
  \label{lem:nonexistence}
  Suppose $\Omega$ is uniformly Lipschitz and $f$ satisfies \ref{hyp:bistable}, except $\int_0^1 f < 0$.
  Then there exists $R_* > 0$ such that if $\Omega^\cc$ contains a ball of radius $R_*$, then \eqref{main} has no positive bounded solutions.
\end{lemma}
In particular, every uniformly Lipschitz epigraph satisfies these domain hypotheses.
We note that the regularity of $\Omega$ should be irrelevant: any positive bounded solution of \eqref{main} in a possibly irregular $\Omega$ should be a nontrivial subsolution of \eqref{main} in $B_{R_*}^\cc$.
Then an iteration argument should yield a positive bounded solution in $B_{R_*}^\cc$, which Lemma~\ref{lem:nonexistence} forbids.
Making this rigorous would require interpreting \eqref{main} in less regular domains, which would take us too far afield.
\begin{proof}
  Let $u$ be a bounded nonnegative solution of \eqref{main} and let $v \coloneqq 1 - u$.
  As noted in the introduction, the maximum principle implies that $0 \leq u \leq 1$, so the same holds for $v$.
  Now define $g(t) \coloneqq -f(1 - t)$, which satisfies \ref{hyp:bistable}.
  Then $v$ satisfies the inhomogeneous Dirichlet problem
  \begin{equation}
    \label{inhom}
    \begin{cases}
      (-\Delta)^s v = g(v) & \text{in } \Omega,\\
      v = 1 & \text{in } \Omega^\cc.
    \end{cases}
  \end{equation}
  Given $R>0,$ let $v_R$ denote the variational minimizer for \eqref{main} with $f \mapsto g$ and $\Omega \mapsto B_R$, as in the preceding proof.
  In particular, we keep the vanishing exterior data for $v_R$.
  There exists $\eta \in (0, 1)$ such that $g>0$ in $[\eta,1)$.
  By \eqref{eq:minimizer-to-1}, there exists $R_* > 0$ such that $\max v_{R_*} \geq \eta$.

  We first use a sliding argument to show that $v \geq \eta$.
  Translating, we may assume that $B_{R_*} \subset \Omega^\cc$.
  The strong maximum principle implies that $\max v_{R_*} < 1$, so $v_{R_*} \leq v$ because $v \equiv 1$ in $\Omega^\cc$.
  Since $g(0) = 0$, every translate of $v_{R_*}$ is a subsolution of \eqref{inhom} but not a solution.
  Sliding $v_{R_*}$ in an arbitrary direction, the strong maximum principle rules out a first touching point, so $v \geq v_{R_*}(\anon - z)$ for all $z \in \R^d$.
  In particular, $v \geq \max v_{R_*} \geq \eta$ globally.

  Let $x_n \in \Omega$ satisfy $v(x_n) \to \inf v$.
  By Lemmas~\ref{boundary-reg} and \ref{limits}, the shifts $u(\anon + x_n)$ converge along a subsequence to a solution $u_\infty$ of \eqref{main} in a limiting domain $\Omega_\infty$, and $v_\infty \coloneqq 1 - u_\infty$ attains its minimum $\inf v \geq \eta$ at the origin.
  If $0 \notin \Omega_\infty$, then $v_\infty(0) = 1$.
  Otherwise, $v_\infty$ is $\m{C}^{2,\al}$ near $0$ by Lemma~\ref{boundary-reg}, and \eqref{fractional} yields $0 \geq (-\Delta)^s v_\infty(0) = g\bigl(v_\infty(0)\bigr)$, which forces $v_\infty(0) = 1$ because $g > 0$ in $[\eta, 1)$.
  In either case, $\inf v = 1$, so $v \equiv 1$ and $u \equiv 0$.
\end{proof}
Following~\cite{BerCafNir97b}, we next record a maximum principle for solutions of \eqref{main} that converge to $1$ in the interior.
\begin{lemma}
  \label{MP-shift}
  Let $f$ satisfy \ref{hyp:bistable}, let $\Omega$ contain arbitrarily large balls, and let $u$ solve \eqref{main} and converge to 1 in the interior.
  Then there exists $L > 0$ such that if $v \in (H_\loc^s \cap \m{C})(\R^d)$ and $0 \leq v \leq 1$, the following holds.
  If $(-\Delta)^s v \leq f(v)$ weakly in $\{\delta_\Omega > L\}$ and $v \leq u$ outside this region, then $v \leq u$ everywhere.
\end{lemma}
\begin{proof}
  Because $f'(1) < 0$ and $f \in \m{C}_\loc^1$, there exists $\kappa \in (0, 1)$ such that in $[\kappa, 1]$, $f' \leq f'(1)/2 < 0$.
  Since $u \to 1$ in the interior, there exists $L > 0$ such that $u \geq \kappa$ in $\Omega_L \coloneqq \{\delta_\Omega > L\}.$
  Suppose $v$ satisfies the hypotheses of the lemma.
  Then the difference $w \coloneqq v - u$ satisfies
  \begin{equation*}
    \m{L} w \coloneqq (-\Delta)^s w - \frac{f(v) - f(u)}{v - u} \tbf{1}_{v \neq u} w \leq 0 \quad \text{in } \Omega_L.
  \end{equation*}
  Let $U \coloneqq \{w > 0\}$.
  Then $\kappa \leq u < v \leq 1$ in $U$, so by the definition of $\kappa$ and the mean value theorem, the difference quotient above is at most $f'(1)/2 < 0$.
  It follows from \eqref{Rayleigh} that $\lambda(\m{L},U) \geq \abs{f'(1)}/2 > 0$.
  Also, outside $U$, we have $w \leq 0$ by definition.
  Applying Proposition~\ref{MP}, we see that $w \leq 0$ in $U$, so in fact $U$ is empty and $v \leq u$ globally.
\end{proof}
We now apply this result to epigraphs.
\begin{theorem}
  \label{large}
  Suppose $f$ satisfies \ref{hyp:bistable} and $\Omega$ is the epigraph of a uniformly Lipschitz function $\phi$.
  Then \eqref{main} admits exactly one solution $u$ that converges to $1$ in the interior.
  Moreover, $\partial_y u > 0$, $u$ is stable, and $u$ is the maximal bounded solution of \eqref{main}.
\end{theorem}
\begin{proof}
  A sliding argument identical to that in \cite{BerCafNir97b} proves uniqueness and monotonicity, so we merely summarize it.
  Take another positive bounded solution $v$ of \eqref{main} and let $v_h$ denote its vertical translate, shifted up by $h \tbf{e}_y$.
  Let $L > 0$ be the constant given by Lemma~\ref{MP-shift} and let $H \coloneqq L \sqrt{1 + (\Lip \phi)^2}$, so that
  \begin{equation*}
    \{y - \phi(x') > H\} \subset \{\delta_\Omega > L\}.
  \end{equation*}
  Then $v_H$ satisfies the hypotheses of Lemma~\ref{MP-shift}, so $v_H \leq u$.
  We then slide the solution $v_h$ down from $h = H$ as far as possible while maintaining the ordering $v_h \leq u$.
  Suppose this minimal value $h_*$ of $h$ is still positive.
  The difference $u - v_{h_*}$ is uniformly positive in the strip
  \begin{equation*}
    \Sigma \coloneqq \{h_*/2 < y - \phi(x') < H\}.
  \end{equation*}
  Indeed, supposing otherwise, we can use Lemmas~\ref{boundary-reg} and \ref{limits} to extract subsequential limits $(u^\infty,v^\infty)$ of $(u,v)$ in a limiting domain $\Omega^\infty$ such that $u^\infty \to 1$ in the interior, so $u^\infty>0$, but $u^\infty$ touches $v_{h_*}^\infty$ in $\Omega^\infty$, violating the strong maximum principle.
  It follows that $\inf_\Sigma(u - v_{h_*}) > 0.$
  Using the uniform continuity of $v$, we can therefore slightly reduce $h$ while maintaining $v_h \leq u$ in $\Sigma$.
  However, this means $v_h$ also satisfies Lemma~\ref{MP-shift}, so $v_h \leq u$ globally, contradicting the minimality of $h_*$.
  This contradiction shows that $h_* = 0$ and $v \leq u$, so $u$ is maximal.
  If in addition $v \to 1$ in the interior, then by symmetry $u \leq v$ and hence $u = v$.
  This also shows that $u \geq u_h$ for all $h > 0$, which implies $\partial_y u \geq 0$.
  By the strong maximum principle, we in fact have $\partial_y u > 0$.

  We wish to apply Lemma~\ref{sub-stable} to $v = \partial_y u$.
  We can uniformly bound the $L^1$ norm of $v$ in any unit box using the fundamental theorem of calculus, since $\abss{\partial_y u} = \partial_y u$.
  The weighted estimate required for Lemma~\ref{sub-stable} follows.
  Additionally, one can differentiate the weak form of \eqref{main} to see that $[(-\Delta)^s - f'(u)] v = 0$ weakly in $\Omega$.
  The other hypotheses follow from $\partial_y u > 0$ and interior regularity (Lemma~\ref{boundary-reg}), so by Lemma~\ref{sub-stable}, $u$ is stable.
\end{proof}

\subsection{Epigraphs bounded from below}

In this section, we use the method of moving planes to prove Theorem~\ref{main theorem2}.
We begin with monotonicity, which holds for quite general nonlinearities.
\begin{proposition}
  \label{monotone}
  Assume $f$ satisfies \ref{hyp:nonlin} and $0$ is a stable root of $f$.
  Let $\Omega$ be a uniformly Lipschitz epigraph that is bounded from below.
  If $u$ is a positive bounded solution of \eqref{main}, then $\partial_y u > 0$.
\end{proposition}
This is the first part of Theorem~\ref{main theorem2}.
\begin{proof}
  Let $\Lambda$ be the Lipschitz constant of $f$ on the range of $u$, which is bounded so $\Lambda < \infty$.
  Let $\eta > 0$ be the constant from Lemma~\ref{sparse} with $\abs{a} = 2 \Lambda$, and take $\eps = \abs{f'(0)}/3$.
  Choose $h > 0$ so that the intersection of the slab $\{0 < y < h\}$ with every unit ball has volume at most $\eta.$
  We use this as a small length-scale in the method of moving planes.

  Because the function $\phi$ defining $\Omega$ is bounded from below, we are free to shift it so that $\inf \phi = 0$.
  Given $\mu > 0$, let $\Sigma_\mu \coloneqq \Omega \cap \{y < \mu\}$.
  Define the reflection
  \begin{equation*}
    \tau_\mu(x',y) \coloneqq (x', 2\mu - y)
  \end{equation*}
  through the plane $\{y = \mu\}$ and consider the difference
  \begin{equation*}
    w_\mu \coloneqq \tau_\mu u - u.
  \end{equation*}
  It suffices to show that $w_\mu \geq 0$ in $\Sigma_\mu$ for all $\mu$, as this implies $u$ is nondecreasing in $y$, and the strong maximum principle then yields $\partial_y u > 0$.

  Subtracting the reflection of \eqref{main} from itself, we find
  \begin{equation}
    \label{linear}
    \begin{aligned}
      0 =& \m{L}_\mu w_\mu \coloneqq [(-\Delta)^s + V_\mu] w_\mu\\
      \coloneqq&(-\Delta)^s w_\mu - \frac{f(\tau_\mu u) - f(u)}{\tau_\mu u - u} \tbf{1}_{\tau_\mu u \neq u} \, w_\mu
    \end{aligned}
  \end{equation}
  in $\Sigma_\mu$ and $\abss{V_\mu} \leq \Lambda$ so $V_\mu \in L^\infty$.

  Define
  \begin{equation*}
    \mu_* \coloneqq \sup \{\mu > 0 : w_m|_{\Sigma_m} \geq 0 \text{ for all } m \leq \mu\},
  \end{equation*}
  with the convention that $\mu_* = 0$ if the above set is empty.
  It suffices to show that $\mu_* = \infty$, so suppose to the contrary that $\mu_* \in [0, \infty)$.
  Moving plane arguments often separately prove that $\mu_* > 0$ and then $\mu_* = \infty$, but in our framework this can be accomplished in one step.

  Because $f \in \m{C}_\loc^1$ and $f'(0) < 0$, there exists $\zeta \in (0, 1)$ such that $-f'\geq 2\abs{f'(0)}/3$ in $[0,\zeta]$.
  We then define the region
  \begin{equation*}
    K \coloneqq \{u \geq \zeta\} \cap \{y \leq \mu_* - h/2\}.
  \end{equation*}
  The following is vacuous if $K$ is empty (in particular if $\mu_* = 0$), so for the moment suppose otherwise.

  To simplify notation, we write $w_*$ in place of $w_{\mu_*}$, and similarly $\Sigma_*$.
  We claim that $w_*$ is uniformly positive in $K$.
  We first explain the intuition and then execute the details.
  By continuity, $w_* \geq 0$.
  Moreover, $u > 0$ in $\Omega$, so its reflection is positive on $\partial\Omega \cap \{y < \mu_*\}$.
  In particular, along this lower boundary of $\Sigma_*$, we have $w_* > 0.$
  It follows that $w_*$ is not identically zero, so by the strong maximum principle, $w_* > 0$ in $\Sigma_*$.
  Since this also holds on the lower boundary of $\Sigma_*$, the only place $w_*$ can vanish is the line of symmetry $\{y = \mu_*\}$, where $w_* = 0$ by definition.
  Thus $w_*$ is uniformly positive in $A \cap \Sigma_* \cap \{y \leq \mu_* - h/2\}$ for any bounded set $A$.
  As we expand $A$, the danger is that $w_*$ might degenerate to zero along a sequence tending to infinity laterally.
  Due to the strong maximum principle, this would require $u$ to likewise degenerate to zero.
  The condition $u \geq \zeta$ in $K$ prevents this, and ensures that $\inf_K w_* > 0$.

  We now make the limiting argument rigorous.
  Suppose for the sake of contradiction that $w_* \to 0$ along a sequence of points $(x_n) = (x_n',y_n) \in K$.
  We shift laterally by $x_n'$ while leaving the vertical coordinate unchanged.
  This is acceptable because $y_n \in [0, \mu_* - h/2]$ remains uniformly bounded.
  In particular, using Lemma~\ref{boundary-reg}, we can extract convergent subsequences of the numbers $y_n,$ the functions $u(x'+x_n',y)$, and the domains $\Omega - (x_n',0)$.
  Call the limits $y^\infty$, $u^\infty$, and $\Omega^\infty$, with corresponding reflected difference $w_*^\infty$ and sublevel set $\Sigma_*^\infty$.
  By the choice of sequence $(x_n)$,
  \begin{equation}
    \label{vanishing}
    w_*^\infty(0,y^\infty) = 0.
  \end{equation}

  By Lemma~\ref{limits}, $u^\infty$ solves \eqref{main} in $\Omega^\infty$.
  Since $u \geq \zeta$ in $K$, $u^\infty(0,y^\infty) \geq \zeta > 0$, so $u^\infty$ is a bounded \emph{positive} solution of \eqref{main} in $\Omega^\infty$ and $(0,y^\infty) \in \Omega^\infty.$
  Moreover, $y^\infty \leq \mu_* - h/2 < \mu_*$ by the definition of $K$, so we in fact have
  \begin{equation}
    \label{inside}
    (0, y^\infty) \in \Omega^\infty \cap \{y < \mu_*\} = \Sigma_*^\infty.
  \end{equation}
  We now consider $w_*^\infty$.
  Because $u^\infty$ satisfies \eqref{main}, $w_*^\infty$ likewise satisfies an analogue of \eqref{linear} in $\Sigma_*^\infty$.
  By continuity, $w_*^\infty \geq 0$ in $\Sigma_*^\infty$.
  Moreover, because $u^\infty > 0$ in $\Omega^\infty$, we have $w_*^\infty > 0$ on the lower boundary $\partial\Omega^\infty \cap \{y < \mu_*\}$ of $\Sigma_*^\infty$.
  As described earlier, the strong maximum principle therefore yields
  \begin{equation*}
    w_*^\infty > 0 \quad \text{in } \Sigma_*^\infty.
  \end{equation*}
  This, however, contradicts \eqref{vanishing} and \eqref{inside}.
  The contradiction proves that in fact
  \begin{equation}
    \label{uniform-lower}
    \inf_K w_* > 0.
  \end{equation}

  It follows from \eqref{uniform-lower} and uniform continuity that there exists $\delta \in (0, h/2]$ such that $w_\mu > 0$ in $K$ whenever $\mu - \mu_* \leq \delta.$
  We prove a maximum principle in the complementary region $\Sigma_\mu \setminus K$ for all $\mu \in (\mu_*, \mu_* + \delta]$.
  Because $u = 0$ outside $\Omega$, $w_\mu \geq 0$ in both $K$ and $\Omega^\cc \cap \{y < \mu\}$.
  Thus if we define $U \coloneqq \{w_\mu < 0\} \cap \{y < \mu\}$, then $U \subset \Sigma_\mu \setminus K.$
  Let $S \coloneqq \{\mu_* - h/2 < y < \mu\}$, which is a slab of height at most $h$ because
  \begin{equation*}
    \mu \leq \mu_* + \delta \leq \mu_* + h/2.
  \end{equation*}
  Within $S$, we have $\abss{V_\mu} \leq \Lambda$.
  In $U \setminus S$, we have $\tau_\mu u < u \leq \zeta$, so by the mean value theorem and the definition of $\zeta$, $V_\mu \geq 2 \abs{f'(0)}/3$.
  It follows that in $U$,
  \begin{equation*}
    V_\mu \geq 2 \abs{f'(0)}/3 - 2 \Lambda \, \tbf{1}_S.
  \end{equation*}
  Expanding the domain can only decrease the principal eigenvalue.
  Therefore the choice of $h$ at the beginning of the proof and Lemma~\ref{sparse} yield
  \begin{align*}
    \lambda(\m{L}_\mu,U) &\geq 2 \abs{f'(0)}/3 + \lambda\bigl((-\Delta)^s - 2 \Lambda \, \tbf{1}_S, U\bigr)\\
                     &\geq 2 \abs{f'(0)}/3 + \lambda\bigl((-\Delta)^s - 2 \Lambda \, \tbf{1}_S, \R^d\bigr) \geq \abs{f'(0)}/3 > 0.
  \end{align*}

  Now, $w_\mu$ is odd with respect to the plane $\{y = \mu\}$, as $\tau_\mu w_\mu = -w_\mu$.
  Also, because $u = 0$ outside $\Omega$, we have $w_\mu \geq 0$ in $\{y < \mu\} \setminus U$.
  Letting $\{y < \mu\}$ take the place of the half-space $\R_+^d$, we can apply Corollary~\ref{MP-odd}, the maximum principle for odd functions, to conclude that $w_\mu \geq 0$ in $U$.
  (Here we use the fact that $u \in H_\loc^s(\R^d)$ by assumption, so the same holds for $w_\mu$.)
  In fact this shows that $U$ is empty and $w_\mu \geq 0$ in $\Sigma_\mu$.
  This holds for all $\mu \leq \mu_* + \delta$, contradicting the definition of $\mu_*$.
  Through this contradiction, we see that $\mu_* = \infty$, and as explained earlier, this completes the proof.
\end{proof}
We now aim to prove the second part of Theorem~\ref{main theorem2}, namely uniqueness for bistable nonlinearities in epigraphs that are bounded from below, and nonexistence for field-type nonlinearities.
Because $u$ is bounded and increasing in $y$, it has a well-defined pointwise limit as $y \to \infty$.
\begin{corollary}
  \label{limit-stable}
  Take $u$ as in Proposition~\ref{monotone}.
  Then the limit $u_\infty(x') = \lim_{y \to \infty}u(x',y)$ is a stable solution of \eqref{1}.
\end{corollary}
\begin{proof}
  Lemma~\ref{limits} implies that $u_\infty$ solves \eqref{1}.
  Thus it remains to verify stability.
  Differentiating \eqref{main} in $y$, we see that $v \coloneqq \partial_y u$ satisfies $v \geq 0$ and in $\Omega$, $v > 0$ by Proposition~\ref{monotone} and $\m{L} v = 0$ for $V \coloneqq -f'(u)$.
  Applying Lemma~\ref{sub-stable} as in the proof of Theorem~\ref{large}, we see that $\lambda(\m{L},\Omega) \geq 0$.
  Now define $U_n \coloneqq \Omega - n \tbf{e}_y$ and $V_n(x) \coloneqq -(f' \circ u)(x + n \tbf{e}_y)$.
  Let $U = \R^d$ and $V \coloneqq -f' \circ u_\infty$.
  Then the collection $(U_n,V_n,U,V)$ satisfies the hypotheses of Lemma~\ref{limit}, so
  \begin{equation*}
    \lambda\bigl((-\Delta)^s - f' \circ u_\infty, \R^d\bigr) \geq \limsup_{n \to \infty} \lambda(\m{L}_n, U_n) = \lambda(\m{L},\Omega) \geq 0,
  \end{equation*}
  with the equality following from translation invariance.
\end{proof}
\begin{corollary}
  \label{const}
  If $f$ satisfies \ref{hyp:bistable}, then the solution $u$ converges to $1$ in the interior.
  If $f$ satisfies \ref{hyp:field}, then \eqref{main} has no positive bounded solution.
\end{corollary}
\begin{proof}
  First consider bistable nonlinearities satisfying \ref{hyp:bistable}, so $f$ has two stable roots, $0$ and $1$.
  By Theorem~\ref{main theorem}, the only bounded stable solutions of \eqref{1} are $\{0,1\}$.
  Because $u > 0$ and $\partial_y u > 0$ in $\Omega$, the only possibility for the pointwise limit $u_\infty$ from Corollary~\ref{limit-stable} is $1$.
  Suppose for the sake of contradiction that the convergence is not uniform.
  That is, there exists a sequence of points $(x_n)$ such that $y_n - \phi(x_n') \to \infty$ but $u(x_n) \not \to 1$.
  Using Lemmas~\ref{boundary-reg} and \ref{limits}, we can extract a locally uniform subsequential limit $u_*$ solving \eqref{1}.
  Applying Lemma~\ref{limit} as in the proof of Corollary~\ref{limit-stable}, we see that $u_*$ is stable in $\R^d$, and thus by Theorem~\ref{main theorem} either $0$ or $1$.
  It is not $1$ by hypothesis, so it must be zero.
  Now consider the vertical path $x_n(t) \coloneqq x_n + t \tbf{e}_y$.
  For each $n$, as $t \to \infty$, we have $u\bigl(x_n(t) \bigr) \to 1$.
  Taking $n$ large, we may assume $u\bigl(x_n(0) \bigr) < 1/2$.
  Thus by the intermediate value theorem, there exists $t_n > 0$ such that $u\bigl(x_n(t_n) \bigr) = 1/2$.
  As $n \to \infty$, $y_n - \phi(x_n') + t_n \to \infty$.
  By the uniform Lipschitz condition on $\phi$, it follows that $\dist\bigl(x_n(t_n), \Omega^\cc\bigr) \to \infty$.
  Centering around $x_n(t_n)$ and extracting a locally uniform subsequential limit as above, we obtain a limit $\ti u_*$ that is a stable solution of \eqref{1} but neither $0$ nor $1$ (since it equals $1/2$ at the origin).
  This is impossible, so in fact the convergence to $1$ was uniform all along.

  Now consider field-type nonlinearities satisfying \ref{hyp:field}, and suppose \eqref{main} admits a positive bounded solution $u$.
  Then the only stable root of $f$ is $0$, so by Theorem~\ref{main theorem} and Corollary~\ref{limit-stable}, $u_\infty = 0$.
  This contradicts $u, \partial_y u > 0$ in $\Omega$, so in fact \eqref{main} does not admit any positive bounded solution.
\end{proof}
The second part of Theorem~\ref{main theorem2} now follows from Theorem~\ref{large} and Corollary~\ref{const}.
This completes the proof of Theorem~\ref{main theorem2}.

\section{Stability}
\label{sec:stability}

We show that there is a unique nontrivial strictly stable solution when the domain is $\m{C}^{1,1}$.
\begin{theorem}
  \label{stable}
  If $f$ satisfies \ref{hyp:bistable} and $\phi$ is uniformly $\m{C}^{1,1}$, then \eqref{main} admits exactly one positive bounded solution $u$ that is \emph{strictly stable} in the sense that
  \begin{equation*}
    \lambda\bigl((-\Delta)^{s} - f'(u), \Omega\bigr) > 0.
  \end{equation*}
  This solution coincides with the unique solution that converges to $1$ in the interior.
  If $f$ satisfies \ref{hyp:field}, then \eqref{main} has no positive bounded strictly stable solution.
\end{theorem}
We emphasize that this result does not require $\Omega$ to be bounded from below.
Recall that ``$\phi$ is uniformly $\m{C}^{1,1}$'' indicates that $\nab \phi$ and $\Der^2 \phi$ are uniformly bounded, but we do not assume the same of $\phi$.
We assume this regularity throughout the section.

We begin by recording a boundary Harnack principle.
\begin{proposition}
  \label{BHP}
  Let $U$ be a uniformly $\m{C}^{1,1}$ open set and let $q \in L^\infty(U)$.
  Suppose $v \in \m{C}(\R^d)$ satisfies $v \equiv 0$ in $U^\cc$, $v > 0$ in $U$, and $(-\Delta)^s v = qv$ in $U$.
  Then there exist $C,r > 0$ depending on $d,s$, $\norm{q}_{L^\infty}$ and the $\m{C}^{1,1}$ character of $U$ such that for every $z \in \partial U$ and $x,y \in B_r(z) \cap U$,
  \begin{equation}
    \label{BHP-ineq}
    C^{-1} \leq \frac{v(x)}{v(y)} \frac{\delta_U(y)^s}{\delta_U(x)^s} \leq C.
  \end{equation}
\end{proposition}
\begin{proof}
  This follows from standard results in potential theory, which we summarize.
  Let $\m{A} \coloneqq (-\Delta)^{s}$ and $\m{L} \coloneqq (-\Delta)^{s} - q$.
  There exists $r_*(d,s,\norm{q}_{L^\infty}) > 0$ such that $\lambda(\m{A},B_{r_*}) = \norm{q}_{L^\infty} + 1$.
  It follows that if $D$ is contained in a ball of radius $r_*$, then $\lambda(\m{L},D) \geq 1 > 0$.
  Then Theorem~3.11 in~\cite{CheSon97} states that the pair $(D,q)$ is ``gaugeable,'' meaning there is a finite solution to the gauge problem $\m{L}g|_D = 0$ with $g|_{D^\cc} = 1$.
  If $D$ is $\m{C}^{1,1}$, then Theorem~5.10 in~\cite{CheSon97} states that the Poisson kernels of $\m{A}$ and $\m{L}$ in $D$ are comparable to one another, with ratios bounded by positive constants depending on $d,s,\norm{q}_{L^\infty}$, and the $\m{C}^{1,1}$ character of $D$.
  (This result is originally due to Bogdan and Byczkowski~\cite{BogByc99} and in fact holds in Lipschitz domains.)
  It follows that solutions of $\m{L} v = 0$ in $D$ have the same boundary behavior as that of $\m{A}\psi = 0$.
  The latter satisfy the boundary Harnack principle~\cite{Bogdan97} and vanish like $\delta_D^s$ at the boundary~\cite{RosOtoSer14a}.
  Together, these observations imply \eqref{BHP-ineq} provided we choose $r > 0$ appropriately.
  Let $D$ satisfy $B_{r_*/2}(z) \cap U \subset D \subset B_{r_*}(z) \cap U$ with a $\m{C}^{1,1}$ character bounded by a constant depending on $r_*$ and the $\m{C}^{1,1}$ character of $U$.
  Then we can take $r \coloneqq r_*/4$, for then $B_r(z) \cap U \subset B_{2r}(z) \cap U \subset D$.
\end{proof}
\begin{remark}
  \label{rem:Harnack}
  The same argument allows us to transfer the interior Harnack inequality \cite[Corollary~3.3.7]{FerReaRosOto24} from $(-\Delta)^s$ to $\m{L}$: if $B_{r_*}(x_0) \subset U$, then nonnegative solutions of $\m{L} v = 0$ satisfy $\sup_{B_{r_*/2}(x_0)} v \lesssim \inf_{B_{r_*/2}(x_0)} v.$
\end{remark}
We use these results to show that solutions of \eqref{main} are increasing in a uniform strip near the boundary.
\begin{lemma}
  \label{negative-part}
  Let $u$ be a positive bounded solution of \eqref{main} with $f$ Lipschitz and $f(0) = 0$.
  Then there exists $\delta > 0$ such that $\partial_y u > 0$ when $0 < y - \phi(x') < \delta$, and hence $\sup (\partial_y u)_- < \infty.$
\end{lemma}
\begin{proof}
  Suppose for the sake of contradiction that there exists a sequence of points $x_n' \in \R^{d-1}$ and $h_n \searrow 0$ such that $\partial_y u(x_n) \leq 0$, where $x_n \coloneqq (x_n', \phi(x_n') + h_n)$.
  Let $\bar{x}_n \coloneqq (x_n', \phi(x_n')) \in \partial\Omega$ and define the translated and rescaled domain
  \begin{equation*}
    \Omega_n \coloneqq h_n^{-1}(\Omega - \bar{x}_n),
  \end{equation*}
  and a function $v_n \colon \Omega_n \to \R$ by
  \begin{equation}
    \label{v-def}
    v_n(x) \coloneqq \frac{u\bigl(h_n x + \bar x_n\bigr)}{u\bigl(h_n\tbf{e}_{y} + \bar x_n\bigr)}.
  \end{equation}
  We observe that $0 \in \partial \Omega_n$ and $x_n = \bar x_n + h_n \tbf{e}_y$, so
  \begin{equation}
    \label{v-normalize}
    v_n(\tbf{e}_y) = 1 \And \partial_y v_n(\tbf{e}_y) \leq 0.
  \end{equation}
  Recall $r > 0$ from Proposition~\ref{BHP}.
  We are free to assume that $h_n \leq r/2$, so $u$ satisfies \eqref{BHP-ineq} in $B_{r/2}(\bar x_n) \cap \Omega$.
  Hence \eqref{v-def}, \eqref{v-normalize}, and $\delta_{\Omega_n}(\tbf{e}_y) \asymp 1$ (from the Lipschitz bound on the epigraph) yield
  \begin{equation}
    \label{v-Harnack}
    v_n(x) \asymp \delta_{\Omega_n}(x)^s \quad \text{in } B_{r/(2h_n)}(0) \cap \Omega_n,
  \end{equation}
  with an implied constant that is independent of $n$.
  Moreover, $v_n$ satisfies the rescaled problem
  \begin{equation}
    \label{v-eq}
    \begin{cases}
      (-\Delta)^{s} v_n = h_n^{2s} u(x_n)^{-1} f\bigl(u(x_n) v_n\bigr) \eqqcolon F_n & \text{in } \Omega_n,\\
      v_n = 0 & \text{in } \Omega_n^\cc.
    \end{cases}
  \end{equation}

  We wish to send $n \to \infty$, but we will require uniform integrability to show that subsequential limits satisfy a suitable equation.
  Precisely, we wish to verify \eqref{UI}, which allows us to pass a limit through the weak formulation of $(-\Delta)^s$.
  We thus seek to control
  \begin{equation*}
    I_n(M) \coloneqq \int_{\abs{x} \geq M} \frac{v_n(x)}{\abs{x}^{2s+d}} \d x.
  \end{equation*}
  The Harnack growth bound \eqref{v-Harnack} suffices up to scale $h_n^{-1}$, so we focus on the region beyond this.

  The cone $\Gamma \coloneqq \{y > (\Lip \phi) \abs{x'}\}$ is contained in $\Omega_n$ for every $n$.
  Thus if $0 \leq \psi \in \m{C}_\cc^\infty(\Gamma \cap B_1)$ is not identically zero, the dilation $\psi_R \coloneqq \psi(\anon/R)$ is also supported in $\Omega_n$.
  Scaling implies that $\abs{(-\Delta)^s \psi_R} \lesssim R^{-2s}$.
  Moreover, for $\abs{x} \geq 2R$, we can compute
  \begin{equation}
    \label{tail}
    -(-\Delta)^s \psi_R(x) = \const_{d,s} \int_{B_R} \frac{\psi_R(z)}{\abs{x - z}^{2s + d}} \d z \gtrsim \abs{x}^{-(2s + d)} \int_{B_R} \psi_R \gtrsim R^d \abs{x}^{-(2s + d)}.
  \end{equation}
  Testing \eqref{v-eq} against $\psi_R$, we conclude that
  \begin{equation*}
    -\int_{\abs{x} \geq 2R} v_n (-\Delta)^s \psi_R = \int_{B_{2R}} v_n (-\Delta)^s \psi_R + \m{O}\left(h_n^{2s} \int_{B_R} v_n\right).
  \end{equation*}
  Using \eqref{tail}, this yields the tail bound
  \begin{equation*}
    I_n(2R) \lesssim R^{-(2s + d)} \int_{B_{2R}} v_n + h_n^{2s} R^{-d} \int_{B_R} v_n.
  \end{equation*}
  Now choose $R = r/(4h_n)$, so that \eqref{v-Harnack} applies throughout the right side above.
  We obtain
  \begin{equation*}
    I_n\bigl(r/(2h_n)\bigr) \lesssim h_n^s.
  \end{equation*}
  Meanwhile, for $M \leq r/(2h_n)$, \eqref{v-Harnack} yields
  \begin{equation*}
    \int_{M \leq \abs{x} \leq r/(2h_n)} \frac{v_n(x)}{\abs{x}^{2s+d}} \d x \lesssim M^{-s}.
  \end{equation*}
  In combination, we see that for all $M \geq 1$ and $n \in \N$,
  \begin{equation}
    \label{I-bd}
    I_n(M) \lesssim M^{-s} + h_n^s.
  \end{equation}
  Sending $n \to \infty$ and then $M \to \infty$, we see that \eqref{UI} holds.
  This will allow us to apply Lemma~\ref{limits} below.

  Before doing so, we also require locally uniform continuity in order to extract a subsequential limit.
  We cannot appeal to Lemma~\ref{boundary-reg} because $(v_n)_n$ is not uniformly bounded.
  Instead, we work with Proposition~2.6.9 of \cite{FerReaRosOto24} directly, which requires a uniform weighted $L^\infty$ bound.
  It is still not clear that $(v_n)_n$ satisfies this due to potential large values at lateral infinity where the denominator of \eqref{v-def} is uncontrolled.
  There is a simple workaround: we study a truncation of $v_n$ instead.
  Fix a center $z \in \R^d$ and a large radius $\rho > 0$.
  We study $\h v_n \coloneqq v_n \tbf{1}_{B_{2\rho}(z)}$ in place of $v_n$.
  By \eqref{v-Harnack}, $(\h v_n)_n$ is uniformly bounded.
  Moreover, within $B_\rho(z)$, it satisfies
  \begin{equation}
    \label{trunc-eq}
    \begin{aligned}
      (-\Delta)^s \h v_n(x) &= (-\Delta)^s(v_n - v_n \tbf{1}_{B_{2\rho}(z)^\cc})(x)\\
                            &= F_n(x) + \const_{d,s} \int_{B_{2\rho}(z)^\cc} \frac{v_n(w)}{\abs{x - w}^{2s + d}} \d w,
    \end{aligned}
  \end{equation}
  where $F_n$ is the right side of \eqref{v-eq}.
  Because $f$ is Lipschitz and vanishes at $0$, $\abs{F_n} \lesssim h_n^{2s} \abs{v_n}$, which vanishes locally uniformly as $n \to \infty$.
  Now let $M = 2\rho + \abs{z}$, so that $B_{2\rho}(z)^\cc = B_M^\cc \cup K$ for some compact $K$.
  We can control the integral over $K$ in \eqref{trunc-eq} uniformly for large $n$ via \eqref{v-Harnack}.
  We can bound the integral over $B_M^\cc$ by \eqref{I-bd} because the denominator of the integrand is then comparable to $\abs{w}^{d+2s}$.
  Together, these observations show that the right side of \eqref{trunc-eq} is uniformly bounded in $B_\rho(z)$.
  Thus we can apply \cite[Proposition~2.6.9]{FerReaRosOto24} to $\h v_n$ to conclude that $\h v_n$ and hence $v_n$ are uniformly H\"older within $B_{\rho/2}(z)$.
  Since the ball $B_\rho(z)$ was arbitrary, the sequence $(v_n)_n$ is locally uniformly continuous.

  We now send $n \to \infty$ for both $\Omega_n$ and $v_n$.
  The domain $\Omega_n$ is an epigraph defined by the function
  \begin{equation*}
    \phi_n(x') \coloneqq h_n^{-1}[\phi(h_n x' + x_n') - \phi(x_n')].
  \end{equation*}
  It follows that $\phi_n(0') = 0$ and $\nab^2 \phi_n \to 0$ as $n \to \infty$.
  The sequence $\nab \phi_n(0')$ is uniformly bounded, so we can extract a subsequential limit $\nab \phi_n(0') \to a' \in \R^{d-1}$ along which $\Omega_n \to \{y > a' \cdot x'\} \eqqcolon \Omega_\infty$, a half-space, in the sense of Lemma~\ref{limits}.
  Turning to $(v_n)_n$, the locally uniform continuity proved above ensures that we can extract a subsequence that converges locally uniformly to a limit $v_\infty$.
  And as noted above, $F_n \to 0$ locally uniformly.
  Since \eqref{I-bd} implies \eqref{UI}, we can apply Lemma~\ref{limits} to conclude that $v_\infty$ is weakly $s$-harmonic in $\Omega_\infty$:
  \begin{equation*}
    \begin{cases}
      (-\Delta)^{s} v_\infty = 0 & \text{in } \Omega_\infty,\\
      v_\infty = 0 & \text{in } \Omega_\infty^\cc.
    \end{cases}
  \end{equation*}

  Next, the uniform estimate \eqref{v-Harnack} implies that $v_\infty \asymp (y - a' \cdot x')_+^s$.
  By Theorem~4.1 in \cite{RosOtoSer16}, it follows that $v_\infty = c (y - a' \cdot x')_+^s$ for some $c > 0$ and hence $\partial_y v_\infty(\tbf{e}_y) > 0$.
  On the other hand, we can apply Theorem~2.4.3 and then repeatedly Theorem~2.4.1 of \cite{FerReaRosOto24} to a truncation $\h v_n$ of $v_n$ to see that $(v_n)_n$ converges in $\m{C}^1$ on compact subsets of $\Omega_\infty$.
  Thus \eqref{v-normalize} implies that $\partial_y v_\infty(\tbf{e}_y) \leq 0$, a contradiction.
  From this, the first claim of the lemma follows.
  The second claim is then a consequence of the interior regularity in Lemma~\ref{boundary-reg}.
\end{proof}
We can now show that strictly stable solutions must converge to $1$ in the interior.
\begin{lemma}
  \label{strict-large}
  Suppose $f$ is bistable~\ref{hyp:bistable}.
  If $u$ is a positive bounded strictly stable solution of \eqref{main}, then $u$ converges to $1$ in the interior.
  If instead $f$ is field-type~\ref{hyp:field}, then \eqref{main} has no positive bounded strictly stable solution.
\end{lemma}
\begin{proof}
  First assume \ref{hyp:bistable} and let $u$ be a positive bounded strictly stable solution.
  We argue that $u$ is close to the set $\{0,1\}$ deep in the interior.
  Fix $\eps \in (0, 1/2)$ and suppose for the sake of contradiction that there exists a sequence of points $x_n$ along which $\delta_\Omega(x_n) \to \infty$ and $u(x_n) \in [\eps, 1 - \eps]$.
  Lemmas~\ref{boundary-reg} and~\ref{limits} allow us to extract a subsequence of the translates $u(\anon + x_n)$ that converges locally uniformly to a solution $u_*$ of \eqref{1}.
  By Lemma~\ref{limit}, $u_*$ is stable, and hence Theorem~\ref{main theorem} implies that $u_* \equiv 0$ or $u_* \equiv 1$.
  This contradicts the choice of $(x_n)$, which forces $u_*(0) \in [\eps, 1 - \eps]$.
  We conclude that there exists $L=L(\eps)$ such that $u$ takes values in $[0,\eps] \cup [1 - \eps, 1]$ in $\{\delta_\Omega > L\}$.
  However, $u$ is continuous and this set is connected, so $u$ must take values in either $[0,\eps]$ or $[1 - \eps, 1]$.
  That is, $u$ converges to either $0$ or $1$ in the interior.

  If $f$ instead is field-type~\ref{hyp:field}, similar reasoning implies that $u \to 0$ in the interior because $0$ is the only stable root of $f$.
  Indeed, if there existed $(x_n)_n$ with $\delta_\Omega(x_n) \to \infty$ and $u(x_n) \geq \eps$, then we could extract a stable solution $u_*$ with $u_*(0) \geq \eps$, an impossibility.

  It now suffices to show that $u$ cannot converge to $0$ in the interior.
  Toward a contradiction, suppose this holds.
  It follows that $U \coloneqq \{\partial_y u < 0\}$ is nonempty.
  By Lemma~\ref{negative-part}, $v \coloneqq (\partial_y u)_- \in L^\infty$.
  Let $\m{L} \coloneqq (-\Delta)^{s} -f'(u)$.
  Differentiating \eqref{main}, we see that $\m{L} (\partial_y u) = 0$ in $U$, and it follows that $\m{L}v \leq 0$.
  Thus $v = 0$ in $U^\cc$ and $\m{L}v \leq 0$ in $U$, but $v \not \leq 0$.
  That is, the pair $(\m{L},U)$ does not admit the maximum principle.
  Taking the contrapositive of Proposition~\ref{MP}, we see that $\lambda(\m{L},U) \leq 0$.
  The principal eigenvalue is decreasing in the domain, so $\lambda(\m{L},\Omega) \leq 0$ and $u$ is not strictly stable.
  We conclude that under~\ref{hyp:bistable}, $u \to 1$ in the interior, and under~\ref{hyp:field}, $u$ does not exist.
\end{proof}
This completes the field-type portion of Theorem~\ref{stable}, so in the remainder of the section we assume $f$ is bistable~\ref{hyp:bistable}.
Since there is only one solution that converges to $1$ in the interior (Theorem~\ref{large}), it only remains to verify that it is strictly stable.
We have already shown weak stability ($\lambda \geq 0$), but \emph{strict} stability ($\lambda > 0$) is more delicate.
We first establish the following lemma controlling $\partial_y u$ near the boundary.
\begin{lemma}
  \label{lem:deriv-rate}
  Assume \ref{hyp:bistable} and let $u$ be the positive bounded solution of \eqref{main} that converges to $1$ in the interior.
  Then for any $L > 0,$
  \begin{equation}
    \label{deriv-rate}
    \partial_y u \asymp_L \delta_\Omega^{s-1} \quad \text{where } 0 < \delta_\Omega \leq L.
  \end{equation}
\end{lemma}
\begin{proof}
  The interior and boundary Harnack principles (Remark~\ref{rem:Harnack} and Proposition~\ref{BHP}) imply that $u \asymp \delta_\Omega^s$, because $u \to 1$ uniformly as $\delta_\Omega \to \infty$.
  Using a blowup argument similar to the proof of Lemma~\ref{negative-part}, one can check that there is a uniform $\eta > 0$ such that \eqref{deriv-rate} holds where $\delta_\Omega \leq \eta$.
  Thus it remains to show that $\partial_y u \asymp 1$ in the strip $\delta_\Omega \in [\eta,L]$.

  The upper bound follows from interior regularity (Lemma~\ref{boundary-reg}).
  For the lower, suppose to the contrary that there is a sequence of points in this strip along which $\partial_y u \to 0$.
  Recentering and extracting a subsequential limit via Lemma~\ref{boundary-reg}, Lemma~\ref{limits} yields a nonnegative bounded solution $u_*$ of \eqref{main} in a limiting uniformly Lipschitz epigraph $\Omega_*$ such that $0 \in \Omega_*$ and $\partial_y u_*(0) = 0$.
  (Here we use the higher interior regularity in Lemma~\ref{boundary-reg} to obtain convergence of the derivative.)
  Because $u \to 1$ uniformly in the interior, the same holds for the limit $u_*$.
  The strong maximum principle implies $u_* > 0$, so Theorem~\ref{large} yields $\partial_y u_*(0) > 0$, a contradiction.
  This shows that $\partial_y u \asymp 1$ where $\delta_\Omega \in [\eta, L]$ and completes the proof of \eqref{deriv-rate}.
\end{proof}
We can finally show strict stability.
\begin{proposition}
  \label{strict}
  Assume \ref{hyp:bistable} and let $u$ be the positive bounded solution of \eqref{main} that converges to $1$ in the interior.
  Then $u$ is strictly stable.
\end{proposition}
\begin{proof}
  We study the principal eigenvalue of $\m{L} \coloneqq (-\Delta)^{s} - f'(u)$ in a bounded truncation $G_R$ of $\Omega$ and show that it remains uniformly positive as $G_R$ exhausts $\Omega$.
  Let $y' \coloneqq y - \phi(x')$ denote the height above $\partial\Omega$.
  Because $u \to 1$ uniformly as $y' \to \infty$ and $f \in \m{C}_\loc^1$, there exists $H \geq 2$ such that
  \begin{equation}
    \label{high}
    -f'(u) \geq 2\abs{f'(1)}/3 \ForAll y' \geq H.
  \end{equation}
  
  Given $R \geq H+2$, we would like to work in the sheared cylinder where $\abs{x'} < R$ and $y' \in (0, R)$, but its boundary has corners that needlessly complicate the theory.
  We therefore introduce a $\m{C}^{1,1}$ proxy for this cylinder.
  Let $G_R$ be a uniformly-in-$R$ $\m{C}^{1,1}$ domain satisfying
  \begin{equation*}
    \{\abs{x'} < R + 1, y' \in (0, R)\} \subset G_R \subset \{\abs{x'} < R + 2, y' \in (0, R)\}.
  \end{equation*}
  Let
  \begin{equation*}
    \lambda_R \coloneqq \lambda(\m{L},G_R)
  \end{equation*}
  denote the principal eigenvalue of $\m{L}$ in $G_R$.
  Let $R$ take integer values so the domains $(G_R)_R$ are nested.
  Then the sequence $(\lambda_R)_R$ is decreasing in $R$ and
  \begin{equation}
    \label{exhaust}
    \lim_{R \to \infty} \lambda_R = \lambda(\m{L},\Omega).
  \end{equation}
  The principal eigenvalue $\lambda_R$ has an attendant principal Dirichlet eigenfunction $\psi_R > 0$ normalized by $\norm{\psi_R}_{L^\infty} = 1$ and satisfying
  \begin{equation*}
    \begin{cases}
      \m{L} \psi_R = \lambda_R \psi_R & \text{in } G_R,\\
      \psi_R = 0 & \text{in } G_R^\cc.
    \end{cases}
  \end{equation*}
  To constrain $\lambda_R$, we integrate the above equation against $u' \coloneqq \partial_y u > 0$ to obtain
  \begin{equation}
    \label{ratio}
    \lambda_R = \frac{\int_{G_R} u' \m{L} \psi_R}{\int_{G_R} u' \psi_R} \eqqcolon \frac{\m{N}_R}{\m{D}_R}.
  \end{equation}
  Our aim is to show that $\m{N}_R \gtrsim \m{D}_R$ uniformly in $R$.
  We are done if $\lambda_R \geq \abs{f'(1)}/3 > 0$ for all $R$, so suppose there exists $R_0 \geq H+2$ such that
  \begin{equation}
    \label{small-eigenvalue}
    0 \leq \lambda(\m{L},\Omega) \leq \lambda_R \leq \abs{f'(1)}/3 \ForAll R \geq R_0.
  \end{equation}
  The lower bound follows from Theorem~\ref{large} and the inclusion relation for $\lambda$.
  We subsequently assume $R \geq R_0$.

  We begin with the denominator $\m{D}_R$.
  Although the integral extends over the entire region $G_R$ with $y' < R$, we claim that it is dominated by the contribution from a bounded strip $y' \lesssim 1$.
  This effectively ``pins'' the value of the bulk integral $\m{D}_R$ to the behavior of $u'$ and $\psi_R$ near $\partial\Omega$.
  This is advantageous because, as we shall see, the numerator $\m{N}_R$ in \eqref{ratio} has a contribution from $\partial\Omega$.
  This connection allows us to show that $\m{N}_R$ and $\m{D}_R$ are comparable.
  
  Define
  \begin{equation*}
    U_R \coloneqq G_R \cap \{y' > H\} \And S_R \coloneqq G_R \cap \{y' < H\}.
  \end{equation*}
  Then we can write
  \begin{equation*}
    \m{D}_R = \int_{U_R} u' \psi_R + \int_{S_R} u' \psi_R.
  \end{equation*}
  We wish to show that
  \begin{equation}
    \label{pin}
    \int_{U_R} u' \psi_R \lesssim \int_{S_R} u' \psi_R,
  \end{equation}
  which will imply that
  \begin{equation*}
    \m{D}_R \asymp \int_{S_R} u' \psi_R.
  \end{equation*}
  As a first step toward \eqref{pin}, observe that Lemma~\ref{boundary-reg} implies that $u' \lesssim 1$ in $U_R$, so
  \begin{equation}
    \label{small-deriv}
    \int_{U_R} u' \psi_R \lesssim \int_{U_R} \psi_R.
  \end{equation}
  Next, we use the choice of $H$ to obtain a ``spectral gap'' in $U_R$.
  Combining \eqref{small-eigenvalue} and \eqref{high}, we have
  \begin{equation*}
    -f'(u) \geq \lambda_R + \abs{f'(1)}/3.
  \end{equation*}
  It follows that
  \begin{equation}
    \label{gap}
    \int_{U_R} \psi_R \leq \frac{3}{\abs{f'(1)}} \int_{U_R} [-f'(u) - \lambda_R] \psi_R = - \frac{3}{\abs{f'(1)}} \int_{U_R} (-\Delta)^{s} \psi_R.
  \end{equation}
  Now, the antisymmetry of the kernel in $(-\Delta)^{s}$ implies that
  \begin{equation}
    \label{mean-zero}
    \int_{\R^d} (-\Delta)^{s} \psi_R = 0.
  \end{equation}
  Moreover, because $\psi_R \equiv 0$ in $G_R^\cc$ and $\psi_R > 0$ in $G_R$, it follows from the definition of $(-\Delta)^{s}$ that
  \begin{equation}
    \label{outside}
    \int_{G_R^\cc} (-\Delta)^{s} \psi_R < 0.
  \end{equation}
  Combining \eqref{mean-zero} and \eqref{outside}, we see that
  \begin{equation*}
    \int_{G_R} (-\Delta)^{s} \psi_R > 0
  \end{equation*}
  and therefore
  \begin{equation}
    \label{IBP}
    - \int_{U_R} (-\Delta)^{s} \psi_R < \int_{S_R} (-\Delta)^{s} \psi_R.
  \end{equation}
  By the definition of $\psi_R$ and \eqref{small-eigenvalue}, we have
  \begin{equation*}
    (-\Delta)^{s} \psi_R = [f'(u) + \lambda_R] \psi_R \leq 2 \norm{f'}_{L^\infty(0,1)} \psi_R.
  \end{equation*}
  Combining \eqref{small-deriv}, \eqref{gap}, and \eqref{IBP}, we find
  \begin{equation}
    \label{upper-lower}
    \int_{U_R} u' \psi_R \lesssim \int_{S_R} \psi_R.
  \end{equation}
  It follows that
  \begin{equation*}
    \m{D}_R \lesssim \int_{S_R} (u' + 1) \psi_R.
  \end{equation*}
  Lemma~\ref{lem:deriv-rate} implies that $u' \gtrsim 1$ in $S_R$, so
  \begin{equation*}
    \int_{S_R} \psi_R \lesssim \int_{S_R} u' \psi_R,
  \end{equation*}
  and hence \eqref{upper-lower} yields
  \begin{equation*}
    \m{D}_R \asymp \int_{S_R} u' \psi_R.
  \end{equation*}

  We next show that we can slightly shrink the domain without significantly changing the value of $\m{D}_R$.
  In particular, we can remove the lateral region where $\abs{x'} \in [R,R+2]$, as the boundary in this region poses needless technical challenges.
  Define
  \begin{equation}
    \label{D-cut-def}
    \widetilde{\m{D}}_R \coloneqq \int_{\abs{x'} < R, y' < H} u' \psi_R.
  \end{equation}
  We argue that the contribution to $\m{D}_R$ from the annulus
  \begin{equation*}
    A_+ \coloneqq \{\abs{x'} \in [R,R+2], y' < H\}
  \end{equation*}
  is comparable to that from
  \begin{equation*}
    A_- \coloneqq \{\abs{x'} \in [R-2,R], y' < H\}.
  \end{equation*}
  This will imply that $\m{D}_R \asymp \widetilde{\m{D}}_R$.
  To see this, consider a pair of points $x_\pm \in A_\pm$ with the same values of $y'$ and of the angular coordinate $x'/\abs{x'}$.
  By \eqref{deriv-rate}, $u'(x_\pm) \asymp (y')^{s-1}$.
  Moreover, these points are no more than a uniform distance apart (determined by $\Lip \phi$) and $x_+$ is closer to the lateral boundary of $G_R$ satisfying $\abs{x'} \geq R+1$.
  It follows that
  \begin{equation*}
    \delta_{G_R}(x_+) \lesssim \delta_{G_R}(x_-),
  \end{equation*}
  so a chain of boundary and interior Harnack principles (Proposition~\ref{BHP} and Remark~\ref{rem:Harnack}) implies that
  \begin{equation*}
    \psi_R(x_+) \lesssim \psi_R(x_-).
  \end{equation*}
  Now let $T \colon A_- \to A_+$ be a Lipschitz bijection with uniformly bounded Jacobian that preserves the level sets of $y'$ and $x'/\abs{x'}$.
  Then we find
  \begin{equation*}
    \int_{A_+} u' \psi_R = \int_{A_-} (u' \circ T) (\psi_R \circ T) \abs{\det \Der T} \lesssim \int_{A_-} u' \psi_R \abs{\det \Der T} \lesssim \int_{A_-} u' \psi_R.
  \end{equation*}
  It follows that
  \begin{equation}
    \label{D-cut}
    \m{D}_R \asymp \widetilde{\m{D}}_R = \int_{\abs{x'} < R, y' < H} u' \psi_R.
  \end{equation}

  We now turn to the numerator $\m{N}_R$ of \eqref{ratio}.
  In essence, we wish to ``integrate by parts'' to move $\m{L}$ from $\psi_R$ to $u'$, which it annihilates.
  This requires a fractional variant of Green's second identity.
  Several formul\ae~exist in this spirit~\cite{Abatangelo15,Grubb20,RosOtoSer14b}, but our scenario lies outside their hypotheses due to the partial contact between $\partial G_R$ and $\partial \Omega$.
  We therefore opt to directly prove a one-sided version that suffices for our purposes.

  Given $\eps \in (0, 1/2]$, we desingularize our configuration by shifting $G_R$ vertically away from $\partial\Omega$.
  Let $\tau_\eps$ denote the shift by $\eps \tbf{e}_y$, acting directly on sets and on functions by composition.
  Define
  \begin{equation*}
    \m{N}_R^\eps \coloneqq \int_{\tau_\eps G_R} u' \m{L} \tau_{-\eps} \psi_R.
  \end{equation*}
  We first claim that $\m{N}_R^\eps \to \m{N}_R$ as $\eps \to 0$.
  Note that the potential in $\m{L}$ has not shifted, so we have
  \begin{equation*}
    \tau_\eps \m{L} \tau_{-\eps} \psi_R = \tau_\eps [(-\Delta)^s - f'(u)] \tau_{-\eps} \psi_R = [\lambda_R + f'(u) - \tau_\eps f'(u)] \psi_R \quad \text{in } G_R.
  \end{equation*}
  Shifting variables, we can thus write
  \begin{equation*}
    \m{N}_R^\eps = \int_{G_R} (\tau_\eps u') (\tau_\eps \m{L} \tau_{-\eps} \psi_R) = \int_{G_R} (\tau_\eps u') [\lambda_R + f'(u) - \tau_\eps f'(u)] \psi_R.
  \end{equation*}
  Every term but $\tau_\eps u'$ is uniformly bounded.
  For this, \eqref{deriv-rate} and interior estimates (Lemma~\ref{boundary-reg}) imply that $\tau_\eps u' \lesssim \delta_\Omega^{s - 1} \vee 1$, which is independent of $\eps$ and integrable in the bounded domain $G_R$.
  It follows from dominated convergence that $\m{N}_R^\eps \to \m{N}_R$ as $\eps \to 0$.

  We now bound $\m{N}_R^\eps$ from below uniformly in $\eps$.
  Because $\psi_R \in H^s$ and $\tau_{-\eps} \psi_R$ is supported in $\Omega$, $\tau_{-\eps} \psi_R$ is a valid test function for the weak identity $\m{L} u' = 0$.
  Therefore $\int_{\R^d} u' \m{L} \tau_{-\eps} \psi_R = 0$.
  Splitting the integral over $\tau_\eps G_R$ and its complement, we find
  \begin{equation}
    \label{N-complement}
    \m{N}_R^\eps = \int_{\tau_\eps G_R} u' \m{L} \tau_{-\eps} \psi_R = \int_{(\tau_\eps G_R)^\cc} u' [-(-\Delta)^s \tau_{-\eps} \psi_R].
  \end{equation}
  Now $\tau_{-\eps} \psi_R  \geq 0$ and $\tau_{-\eps} \psi_R \equiv 0$ in $(\tau_\eps G_R)^\cc$, so $-(-\Delta)^s \tau_{-\eps} \psi_R \geq 0$ in the same region.
  Since $u' \geq 0$, the integrand in \eqref{N-complement} is nonnegative.
  Thus to obtain a lower bound, we are free to discard much of $(\tau_\eps G_R)^\cc$, treating only the thin slab
  \begin{equation*}
    \Sigma \coloneqq \{\abs{x'} < R, y' \in (0, \eps)\},
  \end{equation*}
  which is vertically bounded between a $\m{C}^{1,1}$ graph and its $\eps$-shift.

  In this slab, \eqref{deriv-rate} implies that $u' \asymp (y')^{s-1}$, so it remains to control $(-\Delta)^s \tau_{-\eps} \psi_R$.
  To simplify the notation, we study $(-\Delta)^s \psi_R$ and then shift.
  Define the function $\h \psi_R \colon \R^{d-1} \to \R$ by
  \begin{equation*}
    \h \psi_R(x') \coloneqq \psi_R(x', y'=1) = \psi_R\bigl(x', y = \phi(x') + 1\bigr),
  \end{equation*}
  which serves as a convenient reference to compare values of $\psi_R$ near the boundary.
  Then boundary and interior Harnack principles (Proposition~\ref{BHP} and Remark~\ref{rem:Harnack}) imply that
  \begin{equation}
    \label{reference}
    \psi_R \asymp \delta_\Omega^s \h \psi_R \ForAll \abs{x'} \leq R + \tfrac{1}{2} \enspace\text{and}\enspace y' \leq H.
  \end{equation}
  Fix $p' \in \R^{d-1}$ with $\abs{p'} \leq R$ and $h \in (0, 1/2]$.
  We control $(-\Delta)^s \psi_R$ at the point $p = (p', y' = -h) \in G_R^\cc$:
  \begin{equation}
    \label{op-near}
    -(-\Delta)^s \psi_R(p) = \const_{d,s} \int_{G_R} \frac{\psi_R(x)}{\abs{x - p}^{2s + d}} \ds x.
  \end{equation}
  Since we only need a lower bound, it suffices to treat the contribution from the scale-$h$ region $\m{P} \coloneqq \{\abs{x'-p'} \leq h, y' \in [h/2,h]\}$.
  For $x \in \m{P}$, \eqref{reference} and interior Harnack for $\h \psi_R$ yield
  \begin{equation*}
    \abs{x - p} \asymp h \And \psi_R(x) \asymp h^s \h \psi_R(x') \asymp h^s \h \psi_R(p').
  \end{equation*}
  Using these in~\eqref{op-near}, we find
  \begin{equation*}
    -(-\Delta)^s \psi_R(p) \geq \const_{d,s} \int_{\m{P}} \frac{\psi_R(x)}{\abs{x - p}^{2s + d}} \ds x \asymp h^{-s-d} \abs{\m{P}} \h\psi_R(p') \asymp h^{-s} \h\psi_R(p').
  \end{equation*}
  Shifting by $\eps$, this implies that
  \begin{equation*}
    -(-\Delta)^s \tau_{-\eps} \psi_R(x) \gtrsim (\eps - y')^{-s} \h\psi_R(x') \quad \text{in } \Sigma.
  \end{equation*}
  Gathering these observations in \eqref{N-complement}, shear invariance yields
  \begin{equation*}
    \m{N}_R^\eps \gtrsim \int_\Sigma (y')^{s-1} (\eps - y')^{-s} \h\psi_R(x') = \left(\int_0^\eps (y')^{s-1} (\eps - y')^{-s} \d y'\right) \left(\int_{\abs{x'} \leq R} \h \psi_R\right).
  \end{equation*}
  The integral over $y'$ is a beta integral with a value depending on $s$ but independent of $\eps$, so
  \begin{equation*}
    \m{N}_R^\eps \gtrsim \int_{\abs{x'} \leq R} \h \psi_R \eqqcolon \widetilde{\m{N}}_R.
  \end{equation*}
  Since the implied constant is independent of $\eps$, we can send $\eps \to 0$ to conclude that
  \begin{equation}
    \label{N-cut}
    \m{N}_R \gtrsim \widetilde{\m{N}}_R.
  \end{equation}
  In light of \eqref{D-cut}, it suffices to show that $\widetilde{\m{N}}_R \gtrsim \widetilde{\m{D}}_R$.
  In the domain of $\widetilde{\m{D}}_R$ from \eqref{D-cut-def}, we have $\delta_\Omega \asymp y'$, $u' \asymp (y')^{s-1}$ by \eqref{deriv-rate}, and $\psi_R \asymp (y')^s \h\psi_R(x')$ by \eqref{reference}.
  Using these bounds in \eqref{D-cut-def}, we find
  \begin{equation*}
    \widetilde{\m{D}}_R = \int_{\abs{x'} < R, y' < H} u' \psi_R \asymp \left(\int_0^H (y')^{2s-1} \d y'\right)\left(\int_{\abs{x'} \leq R} \h \psi_R\right) \asymp \widetilde{\m{N}}_R.
  \end{equation*}
  We can now complete the argument.
  Using \eqref{D-cut} and \eqref{N-cut}, we have
  \begin{equation*}
    \m{N}_R \gtrsim \widetilde{\m{N}}_R \asymp \widetilde{\m{D}}_R \asymp \m{D}_R.
  \end{equation*}
  By \eqref{ratio}, it follows that $\lambda_R \gtrsim 1$ uniformly in $R$.
  Sending $R \to \infty$, \eqref{exhaust} implies that $\lambda(\m{L},\Omega) > 0$.
  This completes the proof of Theorem~\ref{stable}.
\end{proof}

\section*{Acknowledgment}
CG is supported by the National Science Foundation through the award DMS-2516786.
JW is partially supported by the National Key R\&D Program of China (No. 2022YFA1005602), and the Hong Kong General Research Fund ``New frontiers in singular limits of nonlinear partial differential equations''.
KW is supported by the National Natural Science Foundation of China (No. 12401264) and the Yunnan Revitalization Talent Support Program.

\section*{Disclosures of AI assistance}
The core ideas and great majority of the manuscript were written without AI assistance.
Large language models (Gemini Pro, ChatGPT-6, Claude Opus 5.5) contributed to some auxiliary results, particularly the Caccioppoli argument in Proposition~\ref{MP}, and helped polish the final manuscript.
The authors have verified and stand behind the content of the article.

\printbibliography
\end{document}